\pdfoutput=1
\documentclass[11pt,a4paper]{article}

\usepackage[margin=1in,headheight=22pt]{geometry}
\usepackage[T1]{fontenc}
\usepackage{amsmath,amssymb,amsthm,mathtools}
\usepackage{booktabs,array,multirow}
\usepackage{enumitem}
\usepackage{xcolor}
\usepackage{tikz}
\usetikzlibrary{arrows.meta,positioning,calc,shapes.geometric,fit,backgrounds}
\usepackage{fancyhdr}
\usepackage{titlesec}
\usepackage{tcolorbox}
\PassOptionsToPackage{hyphens}{url}
\usepackage[colorlinks=true,linkcolor=navy,citecolor=slate,urlcolor=navy]{hyperref}
\definecolor{navy}{HTML}{1B365D}
\definecolor{slate}{HTML}{4A607A}
\definecolor{softbg}{HTML}{F5F7FA}
\definecolor{bordergray}{HTML}{C8D2DE}
\definecolor{accentred}{HTML}{9E2A2B}
\definecolor{accentteal}{HTML}{1E6B7B}

\titleformat{\section}{\large\bfseries\color{navy}}{\thesection.}{0.6em}{}
\titleformat{\subsection}{\normalsize\bfseries\color{slate}}{\thesubsection.}{0.5em}{}

\renewcommand{\headrulewidth}{0.4pt}
\renewcommand{\headrule}{\hbox to\headwidth{\color{bordergray}\leaders\hrule height \headrulewidth\hfill}}

\theoremstyle{plain}
\newtheorem{theorem}{Theorem}[section]
\newtheorem{proposition}[theorem]{Proposition}
\newtheorem{lemma}[theorem]{Lemma}
\newtheorem{corollary}[theorem]{Corollary}

\theoremstyle{definition}
\newtheorem{definition}[theorem]{Definition}
\newtheorem{example}[theorem]{Example}

\theoremstyle{remark}
\newtheorem{remark}[theorem]{Remark}

\newcommand{\nG}{\mathfrak{n}_G}
\newcommand{\g}{\mathfrak{g}}
\newcommand{\z}{\mathfrak{z}}

\newcommand{\Der}{\operatorname{Der}}
\newcommand{\Inc}{\operatorname{Inc}}
\newcommand{\Hom}{\operatorname{Hom}}
\newcommand{\End}{\operatorname{End}}
\newcommand{\Bil}{\operatorname{Bil}}

\newcommand{\charac}{\operatorname{char}}
\newcommand{\vle}{\preceq_G}
\newcommand{\nvle}{\not\preceq_G}
\newcommand{\HCE}{H_{\mathrm{CE}}}
\newcommand{\ZCE}{Z_{\mathrm{CE}}}
\newcommand{\CCE}{C_{\mathrm{CE}}}
\newcommand{\HL}{HL}
\newcommand{\ZL}{ZL}
\newcommand{\CL}{CL}
\newcommand{\Hrel}{H_{\mathrm{rel}}}
\newcommand{\CR}{CR}

\tcbset{
  mainbox/.style={
    colback=softbg,
    colframe=navy,
    boxrule=0.6pt,
    arc=2pt,
    left=9pt,right=9pt,top=6pt,bottom=6pt
  }
}

\begin{document}
\thispagestyle{empty}

\begin{center}
  {\Large\bfseries\color{navy} Adjoint Leibniz Cohomology, Pirashvili Splitting, and Graded\\[3pt]
  Deformations of Dani--Mainkar Graph Lie Algebras}\\[8pt]
  {\large\bfseries Julien Menet}\\[2pt]
  {\small Independent researcher, Singapore}\\
  {\small\texttt{\href{mailto:julienmenet57@gmail.com}{julienmenet57@gmail.com}}}\\[5pt]
  {\small\color{slate} December 2026}
\end{center}

\vspace{2pt}

\begin{tcolorbox}[mainbox]
\small
\textbf{\color{navy}Abstract.}
For a finite simple graph $G=(V,E)$, the Dani--Mainkar graph Lie algebra $\nG=V_k\oplus E_k$ is $2$-step nilpotent over a field $k$. We determine the degree-$2$ Leibniz cohomology $\HL^2(\nG,\nG)$ and graded adjoint Lie cohomology $\HCE^2(\nG,\nG)_w$ via triangles $t(G)$, nontrivial components $c_{\ge 2}(G)$, and the vicinal preorder $\vle$ with its disjunctive extension $\preceq^\cup_G$. Over any field $k$, invariant symmetric bilinear forms have dimension $\binom{|V|+1}{2}+t(G)$ and the Cartan--Koszul map vanishes iff $G$ is triangle-free. For $\charac(k)\neq 2$, an explicit triangle lift splits Pirashvili's sequence universally for adjoint and trivial coefficients (yielding the closed form $\dim_k\HL^2(\nG,k)=|V|^2+|E|+\sum_{v\in V}\binom{\deg v}{2}$), while $\Hom_{\nG}(S^2\nG,\nG)=\Hrel^0(\nG,\nG)\oplus\mathcal{K}(G)$ isolates $|V|\,c_{\ge 2}(G)$. Over any field $k$, we classify $\HCE^2(\nG,\nG)_w$ in weights $0,-1,-3$ and prove weight-$-2$ vanishing for antichains. Cochain-level characterizations, lifts, decompositions, and vanishing theorems are machine-checked in zero-dependency Lean~4, with quotient dimensions and finite sweeps verified computationally.
\end{tcolorbox}

\vspace{4pt}

\vspace{6pt}

\section{Introduction}

Two-step nilpotent Lie algebras associated with finite simple graphs were introduced by S.~G.~Dani and M.~G.~Mainkar~\cite{DaniMainkar2005} to construct compact nilmanifolds admitting Anosov automorphisms. Given a finite simple graph $G = (V, E)$ and a field $k$, the graph Lie algebra $\nG = V_k \oplus E_k$ has vertex space $V_k$ in degree~$1$ and edge space $E_k$ in degree~$2$, with Lie bracket spanned by $[v_u, v_v] = e_{uv}$ for edges $\{u, v\} \in E$ (under a fixed orientation) and all brackets involving $E_k$ zero. Over fields of characteristic $\neq 2$, Mainkar's isomorphism theorem~\cite{Mainkar2015} shows that $\mathfrak{n}_{G_1} \cong \mathfrak{n}_{G_2}$ as Lie algebras if and only if $G_1 \cong G_2$ as graphs, turning every Lie-theoretic or cohomological invariant of $\nG$ into an exact graph invariant of $G$.

The cohomology of $\nG$ with \emph{trivial} coefficients $\HCE^*(\nG, k)$ has been studied in detail, including Pouseele and Tirao's~\cite{PouseeleTirao2009} characterization of symplectic structures and combinatorial construction of the first and second cohomology groups for arbitrary finite simple graphs, and the comprehensive study of $\HCE^*(\nG, k)$ by Aldi, Butler, Gardiner, Grandini, Lichtenwalner, and Pan~\cite{AldiEtAl2025}, building on the classical cohomological deformation theory of nilpotent Lie algebras~\cite{Vergne1970}. On the operator-theoretic side, building on the vicinal preorder introduced by F\"oldes and Hammer~\cite{FoldesHammer1977,FoldesHammer1978} (see also~\cite{ChvatalHammer1977,MahadevPeled1995,SchochBrandes2016}), nilpotent centroid theory~\cite{Melville1992,BenkartNeher2006}, and the graph-automorphism studies~\cite{DaniMainkar2005,DereMainkar2023,DereWitdouck2023}, our companion paper~\cite{Menet2026} developed a characteristic-free dictionary for degree-$0$ and degree-$1$ operators on $\nG$ (derivations, biderivations, centroids, and the Leger--Luks tower), showing that $\Der_0(\nG) \cong \Inc_k(V, \vle)_{\mathrm{Lie}}$ is governed by the \emph{vicinal preorder} $w \vle u \iff N_G(w) \subseteq N_G[u]$, while the centroid and linear commuting maps are governed by the connected components of $G$.

We now turn to \emph{degree-$2$ cohomology with adjoint and trivial coefficients}, both in the Lie (Chevalley--Eilenberg) and non-skew-symmetric (Leibniz) settings. For any Lie algebra $\g$ and symmetric $\g$-bimodule $M$ over a field $k$, Loday and Pirashvili~\cite{LodayPirashvili1993} introduced Leibniz cohomology $\HL^*(\g, M)$, and Pirashvili~\cite{Pirashvili1994} connected it to Chevalley--Eilenberg cohomology via the long exact sequence
\begin{equation}\label{eq:pirashvili-intro}
  0 \longrightarrow \HCE^2(\g, M) \longrightarrow \HL^2(\g, M) \longrightarrow \Hrel^0(\g, M) \xrightarrow{\;\delta\;} \HCE^3(\g, M),
\end{equation}
where $\Hrel^0(\g, M) = \ker(d^2 : \CR^2(\g, M) \to \CR^3(\g, M))$ is Pirashvili's zeroth relative cohomology (see also Feldvoss--Wagemann~\cite{FeldvossWagemann2021}). For the adjoint module $M = \g$ over $\mathbb{C}$ (and more generally any field of characteristic $\neq 2$), Fialowski, Magnin, and Mandal~\cite{FialowskiMagninMandal2013} established a concrete splitting of $\HL^2(\g, \g)$ in terms of $\HCE^2(\g, \g)$, central symmetric $2$-cocycles $\ZL^2_0(\g, \g)$, and the \emph{coupled-cocycle space} $C(\g)$ governed by the Cartan--Koszul map on invariant symmetric bilinear forms $(S^2 \g^*)^{\g}$ into $\HCE^3(\g, \g)$.

Evaluating this general framework on Dani--Mainkar graph Lie algebras $\nG$ reveals a sharp structural phenomenon: the connecting map $\delta : \Hrel^0 \to \HCE^3$ \emph{never obstructs} lifting on any graph Lie algebra, while the surrounding symmetric equivariant spaces and graded Chevalley--Eilenberg deformation spaces separate three fundamental graph invariants.

\subsection{Summary of Main Results}

Let $G = (V, E)$ be a finite simple graph with $n = |V|$, $m = |E|$, $\bar{m} = \binom{n}{2} - m$ non-edges, $t(G)$ triangles ($K_3$ subgraphs), $i_3(G)$ independent triples ($3$-element independent sets), $c_{\ge 2}(G)$ connected components having at least one edge, $|\vle| = |\{(w, u) \in V^2 : N_G(w) \subseteq N_G[u]\}|$ the size of the vicinal preorder, and $|\preceq^\cup_G| = |\{(\{b, c\}, w) : \{b, c\} \in \overline{E},\; w \in V,\; N_G(w) \subseteq N_G[b] \cup N_G[c]\}|$ the size of the disjunctive vicinal relation. Let $\z(\nG) = I_k \oplus E_k$ be the center of $\nG$, where $I \subseteq V$ is the set of isolated vertices, so $\dim_k \z(\nG) = |I| + m$.

\begin{table}[ht]
\centering
\caption{Three Graph Invariants, Three Cohomological and Equivariant Jobs for Dani--Mainkar Graph Lie Algebras $\nG$.}
\label{tab:three-invariants}
\renewcommand{\arraystretch}{1.24}
\small
\begin{tabular}{@{}>{\raggedright\arraybackslash}p{0.21\textwidth}>{\raggedright\arraybackslash}p{0.22\textwidth}>{\raggedright\arraybackslash}p{0.51\textwidth}@{}}
\toprule
\textbf{\color{navy}Graph Invariant} & \textbf{\color{navy}Field Hyp.} & \textbf{\color{navy}Exact Cohomological Role in $\nG$} \\
\midrule
Triangles $t(G)$ & Arbitrary $k$ (Thms.~\ref{thm:inv-sym}, \ref{thm:ck-triangle-free}); $\charac(k) \neq 2$ (Sec.~\ref{sec:pirashvili}) & Controls extra invariant symmetric bilinear forms $\dim(S^2\nG^*)^{\nG} = \binom{n+1}{2} + t(G)$, Cartan--Koszul vanishing, the FMM coupled-cocycle space $\dim C(\nG) = t(G)\dim\z(\nG)$, and the first quotient $\Hrel^0 / \ZL^2_0$. \\
Nontrivial components $c_{\ge 2}(G)$ & $\charac(k) \neq 2$ & Controls the non-central equivariant symmetric maps $\mathcal{K}(G)$ of dimension $n \cdot c_{\ge 2}(G)$ in the second quotient $\Hom_{\nG}(S^2\nG, \nG) / \Hrel^0$ and the degree-$2$ connectivity theorem (Thms.~\ref{thm:equiv-sym-decomp}--\ref{thm:equiv-connected}). \\
Vicinal relations $(V, \vle)$ and $\preceq^\cup_G$ & Arbitrary $k$ & Controls weight-$0$ deformations $\dim \HCE^2(\nG, \nG)_0 = \binom{n}{2}m - n^2 - m^2 + |\vle|$, weight-$-2$ rigidity for antichains, and weight-$-1$ cohomology $\dim \HCE^2(\nG, \nG)_{-1} = m\bigl(nm - \binom{n}{3} + i_3(G)\bigr) + |\preceq^\cup_G|$ (Thms.~\ref{thm:weight0}--\ref{thm:weight-neg1}). \\
\bottomrule
\end{tabular}
\end{table}

\begin{figure}[ht]
\centering
\begin{tikzpicture}[
  scale=0.96, transform shape,
  box/.style={draw=navy, rounded corners=2pt, fill=softbg, minimum height=0.78cm, inner xsep=6pt, font=\small},
  qbox/.style={draw=accentteal, dashed, rounded corners=2pt, fill=white, inner xsep=5pt, inner ysep=3pt, font=\scriptsize\color{accentteal}, align=center},
  arr/.style={-{Stealth[length=5pt]}, thick, navy},
  inc/.style={draw=slate, thick, -{Stealth[length=5pt]}}
]
  \node[font=\footnotesize\bfseries\color{navy}] at (0.3, 2.45) {Universal Pirashvili Splitting ($\charac k \neq 2$, all graphs $G$)};
  \node[box] (z0) at (-5.7, 1.60) {$0$};
  \node[box] (h2) at (-3.4, 1.60) {$\HCE^2(\nG, \nG)$};
  \node[box] (hl2) at (-0.2, 1.60) {$\HL^2(\nG, \nG)$};
  \node[box] (h0) at (3.1, 1.60) {$\Hrel^0(\nG, \nG)$};
  \node[box] (h3) at (6.5, 1.60) {$\HCE^3(\nG, \nG)$};

  \draw[arr] (z0) -- (h2);
  \draw[arr] (h2) -- (hl2);
  \draw[arr] (hl2) -- (h0);
  \draw[arr, accentred] (h0) -- node[above, yshift=1pt, font=\scriptsize\color{accentred}] {$\delta \equiv 0$} (h3);
  \draw[arr, accentteal, bend left=26] (h0.south) to node[below, yshift=-1pt, font=\scriptsize\color{accentteal}] {$\psi \mapsto [\psi - \operatorname{triangleLift}(\psi)]$} (hl2.south);

  \node[font=\footnotesize\bfseries\color{navy}] at (0.3, -0.30) {The Two-Step Equivariant Symmetric Tower};
  \node[box] (zl0) at (-4.5, -1.15) {$\ZL^2_0(\nG, \nG)$};
  \node[box] (hrel) at (0.3, -1.15) {$\Hrel^0(\nG, \nG)$};
  \node[box] (homs2) at (5.1, -1.15) {$\Hom_{\nG}(S^2\nG, \nG)$};

  \draw[inc] (zl0) -- node[above, font=\scriptsize\color{slate}] {$\subseteq$} (hrel);
  \draw[inc] (hrel) -- node[above, font=\scriptsize\color{slate}] {$\subseteq$} (homs2);

  \node[font=\scriptsize\color{slate}] at (-4.5, -1.85) {$\dim = \binom{n+1}{2}\dim\z$};
  \node[font=\scriptsize\color{slate}] at (0.3, -1.85) {$\dim = \bigl(\binom{n+1}{2}+t\bigr)\dim\z$};
  \node[font=\scriptsize\color{slate}] at (5.1, -1.85) {$\dim\Hrel^0 + n\,c_{\ge 2}(G)$};

  \node[qbox] (q1) at (-2.1, -2.75) {1st Quotient $\cong k^{T(G)} \otimes \z(\nG)$\\[-1pt] $\dim = t(G)\dim\z(\nG)$};
  \node[qbox] (q2) at (2.7, -2.75) {2nd Quotient $\cong \mathcal{K}(G)$\\[-1pt] $\dim = n \cdot c_{\ge 2}(G)$};

  \draw[accentteal, densely dotted, -{Stealth[length=4pt]}] (-2.1, -1.25) -- (q1.north);
  \draw[accentteal, densely dotted, -{Stealth[length=4pt]}] (2.7, -1.25) -- (q2.north);
\end{tikzpicture}
\caption{Top: Pirashvili's exact sequence splits universally for every graph $G$ via the explicit alternating triangle coboundary lift $\operatorname{triangleLift}(\psi)$. Bottom: The two-step symmetric tower separating triangles $t(G)$ from nontrivial connected components $c_{\ge 2}(G)$.}
\label{fig:tower}
\end{figure}
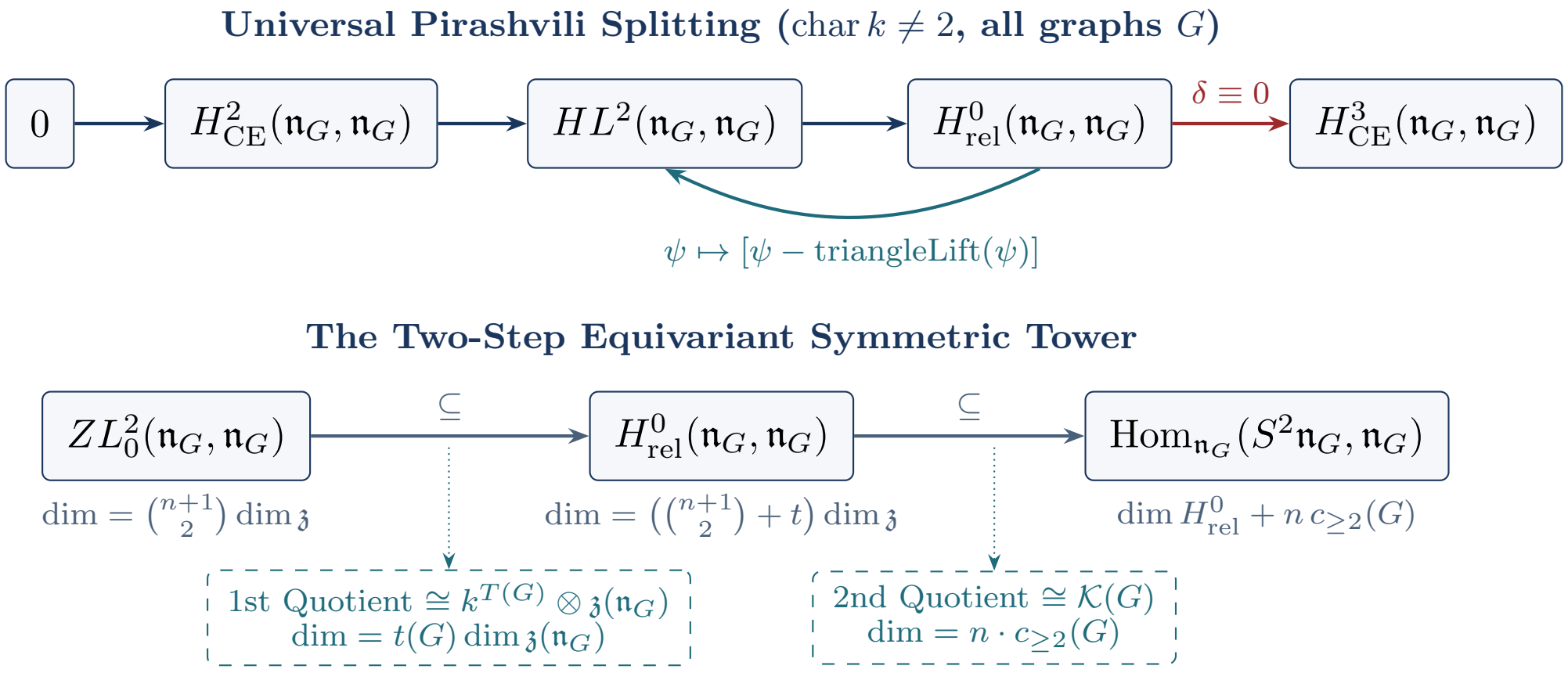

Our principal results fall into four interlocking theorems (summarized in Table~\ref{tab:three-invariants} and Figure~\ref{fig:tower}):
\begin{enumerate}[label=(\arabic*),leftmargin=1.8em]
  \item \textbf{Invariant Symmetric Bilinear Forms \& Cartan--Koszul Rigidity (Section~\ref{sec:inv-forms}, arbitrary field $k$):}
  Over an arbitrary field $k$ (including $\charac(k) = 2$), we prove $(S^2 \nG^*)^{\nG} \cong \Bil^{\mathrm{sym}}(V_k, k) \oplus k^{T(G)}$, hence $\dim_k (S^2 \nG^*)^{\nG} = \binom{n+1}{2} + t(G)$ (Theorem~\ref{thm:inv-sym}). Moreover, the cochain-level Cartan--Koszul map $\Theta(B)(x, y, z) = B([x, y], z)$ vanishes identically on $(S^2\nG^*)^{\nG}$ if and only if $G$ is triangle-free (Theorem~\ref{thm:ck-triangle-free}).
  \item \textbf{Universal Pirashvili Splitting \& Triangle-Free Rigidity (Section~\ref{sec:pirashvili}, $\charac(k) \neq 2$):}
  We show $\Hrel^0(\nG, \nG) = \Hom_{\nG}(S^2 \nG, \z(\nG)) \cong (S^2\nG^*)^{\nG} \otimes \z(\nG)$, whereas symmetric adjoint Leibniz $2$-cocycles form $\ZL^2_0(\nG, \nG) \cong S^2 V_k^* \otimes \z(\nG)$ (Proposition~\ref{prop:h0rel-zl20}). For \emph{every} finite simple graph $G$, every triangle Cartan--Koszul $3$-cocycle is explicitly a Chevalley--Eilenberg $3$-coboundary via an explicit alternating $2$-cochain $\eta = \operatorname{triangleLift}(\psi)$ supported on ordered triangles. Hence Pirashvili's connecting map $\delta$ vanishes identically for both adjoint and trivial coefficients (Theorem~\ref{thm:universal-splitting}), giving explicit splittings (depending on the fixed vertex ordering $<$, or $\operatorname{Aut}_{\mathrm{gr}}(\nG)$-equivariant when $\charac(k) \notin \{2, 3\}$)
  \[
    \HL^2(\nG, \nG) \cong \HCE^2(\nG, \nG) \oplus \Hrel^0(\nG, \nG),
    \qquad
    \HL^2(\nG, k) \cong \HCE^2(\nG, k) \oplus (S^2\nG^*)^{\nG},
  \]
  with exact dimension gaps $(\binom{n+1}{2} + t(G))\dim\z(\nG)$ and $\binom{n+1}{2} + t(G)$. Combined with a characteristic-free recovery of Pouseele--Tirao's formula for $\dim_k \HCE^2(\nG, k)$~\cite{PouseeleTirao2009}, the triangle count cancels identically to yield $\dim_k \HL^2(\nG, k) = n^2 + m + \sum_{v \in V}\binom{\deg(v)}{2}$ for every graph $G$ (Corollary~\ref{cor:trivial-h2}). Evaluating Fialowski--Magnin--Mandal~\cite{FialowskiMagninMandal2013} on $\nG$, every adjoint Leibniz $2$-cocycle splits as $\varphi_{\mathrm{Lie}} + \varphi_{\mathrm{sym}}$ (zero coupled cocycles) if and only if $G$ is triangle-free (Theorem~\ref{thm:fmm-triangle}).
  \item \textbf{The Two-Step Equivariant Symmetric Tower (Section~\ref{sec:tower}, $\charac(k) \neq 2$):}
  While $\Hrel^0(\nG, \nG)$ consists of \emph{central-valued} $\nG$-equivariant symmetric bilinear maps, the full equivariant space $\Hom_{\nG}(S^2\nG, \nG)$ strictly contains $\Hrel^0(\nG, \nG)$ whenever $G$ has at least one edge. We prove the exact direct-sum decomposition
  \[
    \Hom_{\nG}(S^2\nG, \nG) = \Hrel^0(\nG, \nG) \oplus \mathcal{K}(G),
    \qquad
    \dim_k \mathcal{K}(G) = n \cdot c_{\ge 2}(G),
  \]
  where $\mathcal{K}(G)$ is spanned by the componentwise linear-form maps $\kappa_{\lambda, C}(x, y) = \lambda(x)\pi_C(y) + \lambda(y)\pi_C(x)$ for $\lambda \in V_k^*$ and nontrivial connected components $C$ of $G$ (Theorem~\ref{thm:equiv-sym-decomp}). For a nonempty graph without isolated vertices, $G$ is connected iff every $\Phi \in \Hom_{\nG}(S^2\nG, \nG)$ is standard (that is, $\Phi - \kappa_\lambda$ is central-valued; Theorem~\ref{thm:equiv-connected}), providing the exact degree-$2$ counterpart of the small-centroid connectivity theorem in~\cite{Menet2026}.
  \item \textbf{Characteristic-Free Graded Adjoint Lie Cohomology (Section~\ref{sec:graded}, arbitrary field $k$):}
  Over an \emph{arbitrary} field $k$ (including $\charac(k) = 2$), the grading $\nG = V_k \oplus E_k$ splits $\HCE^2(\nG, \nG) = \bigoplus_{w=-3}^{0} \HCE^2(\nG, \nG)_w$. We prove:
  \begin{itemize}[nosep,leftmargin=1.4em]
    \item Every weight-$0$ $2$-cochain is automatically a $2$-cocycle, and rank--nullity on $d^1_0$ with $\ker(d^1_0) = \Der_0(\nG) \cong \Inc_k(V, \vle)$ yields $\dim_k \HCE^2(\nG, \nG)_0 = \binom{n}{2}m - n^2 - m^2 + |\vle|$ (Theorem~\ref{thm:weight0});
    \item Universal weight-$-3$ vanishing: $\HCE^2(\nG, \nG)_{-3} = 0$ for every graph $G$ (Theorem~\ref{thm:weight-neg3});
    \item Every alternating weight-$-2$ Lie $2$-cocycle induces a family of vicinal incidence matrices $(A_e)_{e \in E} \subseteq \Inc_k(V, \vle)$, forcing $\HCE^2(\nG, \nG)_{-2} = 0$ whenever $(V, \vle)$ is an antichain (Theorem~\ref{thm:weight-neg2}), and in particular for every graph of girth $\ge 5$ and minimum degree $\delta(G) \ge 2$ such as cycles $C_n$ ($n \ge 5$) and the Petersen graph $\mathcal{P}$ (Corollary~\ref{cor:girth5-def});
    \item A complete characteristic-free split exact sequence in weight~$-1$ (Theorem~\ref{thm:weight-neg1}),
    \[
      0 \longrightarrow \ZCE^2(\nG, k)_{-3} \otimes E_k \longrightarrow \HCE^2(\nG, \nG)_{-1} \longrightarrow \Inc_k^\cup(G) \longrightarrow 0,
    \]
    yielding $\dim_k \HCE^2(\nG, \nG)_{-1} = m\bigl(nm - \binom{n}{3} + i_3(G)\bigr) + |\preceq^\cup_G|$ for every graph $G$, with universal lower bound $|\preceq^\cup_G| \ge 2\bar{m}$ and equality whenever $G$ has girth $\ge 5$ and $\delta(G) \ge 3$, determining $\HCE^2(\nG, \nG)$ and $\HL^2(\nG, \nG)$ completely in that regime (Corollary~\ref{cor:girth5-full}).
  \end{itemize}
\end{enumerate}

\section{Preliminaries}\label{sec:prelim}

\subsection{Dani--Mainkar Graph Lie Algebras and the Vicinal Preorder}

Throughout, $k$ denotes an arbitrary field unless $\charac(k) \neq 2$ is explicitly stated, and $G = (V, E)$ is a finite simple graph with $n = |V|$ vertices and $m = |E|$ edges. Fix a linear ordering $<$ on $V$ and identify each undirected edge $\{u, v\} \in E$ with the ordered pair $e = (u, v)$ satisfying $u < v$.

\begin{definition}[Dani--Mainkar~\cite{DaniMainkar2005}]\label{def:graph-lie}
Let $V_k = \bigoplus_{u \in V} k v_u$ and $E_k = \bigoplus_{e \in E} k e$. The \emph{graph Lie algebra} $\nG = V_k \oplus E_k$ is the $(n + m)$-dimensional $2$-step nilpotent Lie algebra over $k$ with alternating bilinear bracket defined on basis elements by
\[
  [v_u, v_v] =
  \begin{cases}
    e_{uv} & \text{if } \{u, v\} \in E \text{ and } u < v, \\
    -e_{vu} & \text{if } \{u, v\} \in E \text{ and } v < u, \\
    0 & \text{otherwise},
  \end{cases}
  \qquad [e, x] = [x, e] = 0 \quad (e \in E,\; x \in \nG).
\]
\end{definition}

Because $[\nG, \nG] = E_k$ and $[\nG, [\nG, \nG]] = 0$, the Jacobi identity holds trivially over every field $k$ (including $\charac(k) = 2$). Assigning $\deg(v_u) = 1$ and $\deg(e) = 2$ makes $\nG = (\nG)_1 \oplus (\nG)_2$ a positively $\mathbb{Z}$-graded Lie algebra. Writing $I = \{u \in V : N_G(u) = \emptyset\}$ for the set of isolated vertices of $G$ and $I_k = \operatorname{span}_k\{v_u : u \in I\}$, the center of $\nG$ is $\z(\nG) = I_k \oplus E_k$, of dimension $|I| + m$ over every field $k$~\cite[Proposition~2.2]{Menet2026}.

Recall the \emph{vicinal preorder} $\vle$ on $V$, originally introduced in graph theory by F\"oldes and Hammer~\cite{FoldesHammer1977,FoldesHammer1978} (where threshold graphs are characterized by Dilworth number~$1$ alongside Chv\'atal--Hammer~\cite{ChvatalHammer1977} and Mahadev--Peled~\cite{MahadevPeled1995}; see also Schoch--Brandes~\cite{SchochBrandes2016} for network centrality) and connected to the automorphism and derivation theory of $\nG$ in~\cite{DaniMainkar2005,DereMainkar2023,DereWitdouck2023,Menet2026}:
\[
  w \vle u \;\Longleftrightarrow\; N_G(w) \subseteq N_G[u],
\]
where $N_G(w) = \{x \in V : \{w, x\} \in E\}$ and $N_G[u] = N_G(u) \cup \{u\}$. Its \emph{incidence algebra} is
\[
  \Inc_k(V, \vle) = \bigl\{ A = (A_{w, u}) \in \End_k(V_k) : A_{w, u} = 0 \text{ whenever } w \nvle u \bigr\},
\]
of dimension $|\vle| = |\{(w, u) \in V^2 : w \vle u\}|$. Call $(V, \vle)$ an \emph{antichain} if $w \vle u \implies w = u$ (equivalently $|\vle| = n$ and $\Inc_k(V, \vle)$ consists solely of diagonal matrices). For completeness, we record two elementary graph-theoretic facts about vicinal antichains (the second also appearing in~\cite[Proposition~2.6]{Menet2026}):

\begin{lemma}[Properties of Vicinal Antichains]\label{lem:antichain-props}
Let $G = (V, E)$ be a finite simple graph with $n = |V|$.
\begin{enumerate}[label=(\roman*),nosep,leftmargin=1.6em]
  \item If $(V, \vle)$ is an antichain and $n \ge 2$, then $\delta(G) \ge 2$; in particular, for any $n$, every antichain graph has no isolated edges (every edge shares an endpoint with at least one other edge).
  \item If $G$ has girth $\ge 5$ (no $C_3$ or $C_4$ subgraphs) and $\delta(G) \ge 2$, then $(V, \vle)$ is an antichain.
\end{enumerate}
\end{lemma}

\begin{proof}
For (i), suppose $(V, \vle)$ is an antichain and $u \in V$. If $n \ge 2$ and $\deg(u) = 0$, then $N_G(u) = \emptyset \subseteq N_G[v]$ for any $v \neq u$, giving $u \vle v$, a contradiction. If $\deg(u) = 1$ with unique neighbor $v$, then $N_G(u) = \{v\} \subseteq N_G[v]$ with $u \neq v$, again giving $u \vle v$, a contradiction. Hence $\delta(G) \ge 2$ whenever $n \ge 2$ (and if $n \le 1$, $E = \emptyset$ vacuously).

For (ii), suppose $w \vle u$ with $w \neq u$, and pick distinct $x, y \in N_G(w)$ (since $\delta(G) \ge 2$). If $\{w, u\} \in E$, at least one of $x, y$ (say $x$) is distinct from $u$, and $x \in N_G(w) \subseteq N_G[u]$ forces $\{u, x\} \in E$, forming a triangle $\{w, u, x\}$. If $\{w, u\} \notin E$, then $N_G(w) \subseteq N_G(u)$ forces $x, y \in N_G(u)$, forming a $4$-cycle $(w, x, u, y)$. Both contradict girth $\ge 5$.
\end{proof}

\subsection{Leibniz Cohomology, Pirashvili's Sequence, and Weight Grading}

Let $\g$ be a Lie algebra over $k$ and $M$ a symmetric $\g$-bimodule (i.e., a left $\g$-module with right action $m \cdot x = -x \cdot m$; we focus on the adjoint module $M = \g$ and the trivial module $M = k$). Following Loday--Pirashvili~\cite{LodayPirashvili1993} and Pirashvili~\cite{Pirashvili1994} (with the right-Leibniz conventions of~\cite{FialowskiMagninMandal2013,FeldvossWagemann2021}), the \emph{Leibniz cochain complex} $\CL^p(\g, M) = \Hom_k(\g^{\otimes p}, M)$ has low-degree differentials
\begin{align}
  (d^1 f)(x, y) &= [f(x), y] + [x, f(y)] - f([x, y]), \label{eq:d1} \\
  (d^2 \varphi)(x, y, z) &= [x, \varphi(y, z)] + [\varphi(x, z), y] - [\varphi(x, y), z] \nonumber \\
  &\quad + \varphi(x, [y, z]) + \varphi([x, z], y) - \varphi([x, y], z) \label{eq:d2}
\end{align}
for $M = \g$ (with the first three bracket terms absent when $M = k$). When $\varphi$ is alternating, $[\varphi(x, z), y] = -[y, \varphi(x, z)]$, $-[\varphi(x, y), z] = [z, \varphi(x, y)]$, and $\varphi(x, [y, z]) = -\varphi([y, z], x)$ recover the standard Chevalley--Eilenberg differential, so the alternating subcomplex $\CCE^*(\g, M) = \Hom_k(\Lambda^* \g, M) \subseteq \CL^*(\g, M)$ is indeed a subcomplex, with cohomology $\HCE^*(\g, M)$ and Leibniz cohomology $\HL^*(\g, M) = H^*(\CL^*(\g, M), d)$. In degree~$1$ the complexes coincide ($\CCE^1 = \CL^1$, $B^2_{\mathrm{CE}} = B^2_{\mathrm{Leib}}$), so $\HCE^2(\g, M)$ embeds naturally into $\HL^2(\g, M)$.

Forming the Pirashvili relative quotient complex $\CR^p(\g, M) = \CL^p(\g, M) / \CCE^p(\g, M)$ ($p \ge 2$) and setting $\Hrel^p(\g, M) = H^{p+2}(\CR^*(\g, M))$ yields Pirashvili's exact sequence~\cite{Pirashvili1994}
\begin{equation}\label{eq:pirashvili-exact}
  0 \longrightarrow \HCE^2(\g, M) \longrightarrow \HL^2(\g, M) \longrightarrow \Hrel^0(\g, M) \xrightarrow{\;\delta\;} \HCE^3(\g, M).
\end{equation}
When $\charac(k) \neq 2$, $\CL^2(\g, M) = \CCE^2(\g, M) \oplus \Hom_k(S^2 \g, M)$ splits canonically via symmetrization and antisymmetrization, identifying $\CR^2(\g, M) \cong \Hom_k(S^2 \g, M)$ and characterizing
\begin{equation}\label{eq:h0rel-def}
  \Hrel^0(\g, M) = \bigl\{\psi \in \Hom_k(S^2 \g, M) : d^2\psi \in \CCE^3(\g, M)\bigr\},
\end{equation}
with connecting homomorphism $\delta(\psi) = [d^2\psi] \in \HCE^3(\g, M)$.

For $\g = \nG = V_k \oplus E_k$, the $\mathbb{Z}$-grading $\deg(V_k) = 1$, $\deg(E_k) = 2$ induces a weight grading on $\CCE^p(\nG, \nG)$ and $\CL^p(\nG, \nG)$: a $p$-cochain $\varphi$ has \emph{weight} $w \in \mathbb{Z}$ if $\varphi(x_1, \dots, x_p) \in (\nG)_{\sum \deg(x_i) + w}$. Since the Lie bracket has weight~$0$, the differentials preserve weight, giving the direct-sum decomposition $\HCE^2(\nG, \nG) = \bigoplus_{w=-3}^{0} \HCE^2(\nG, \nG)_w$:
\begin{center}
\footnotesize
\setlength{\tabcolsep}{4.5pt}
\begin{tabular}{@{}cccccc@{}}
\toprule
Weight $w$ & $-3$ & $-2$ & $-1$ & $0$ & $+1$ \\
\midrule
Nonzero blocks & $E{\times}E \to V$ & $V{\times}E \to V,\; E{\times}E \to E$ & $V{\times}V \to V,\; V{\times}E \to E$ & $V{\times}V \to E$ & (none in $\CCE^2$) \\
\bottomrule
\end{tabular}
\end{center}
Since $1 + 1 + 1 = 3$ exceeds the top degree~$2$ of $\nG$, we have $\CCE^2(\nG, \nG)_{+1} = 0$, so $\HCE^2(\nG, \nG)$ is supported entirely in weights $w \in \{-3, -2, -1, 0\}$.

\medskip
\noindent\begin{minipage}{\textwidth}
\centering
\textbf{\small\color{navy}Conventions and Edge Cases}\\[4pt]
\renewcommand{\arraystretch}{1.18}
\footnotesize
\begin{tabular}{@{}>{\raggedright\arraybackslash}p{0.26\textwidth}p{0.69\textwidth}@{}}
\toprule
\textbf{\color{navy}Topic} & \textbf{\color{navy}Convention / Exact Hypothesis} \\
\midrule
Bracket in $\charac(k) = 2$ & Strictly alternating ($[x, x] = 0$, stronger than skew-symmetry); $\CCE^2(\nG, \nG)$ likewise uses strict alternation $\varphi(x, x) = 0$. \\
Isolated vertices \& center & $V = I \sqcup (V \setminus I)$ with $I = \{u \in V : N_G(u) = \emptyset\}$; $[\nG, \nG] = E_k$ and $\z(\nG) = I_k \oplus E_k$ ($\dim_k \z(\nG) = |I| + m$) over every field $k$. \\
Characteristic split & Arbitrary $k$ (\texttt{CommField}) for Sections~\ref{sec:prelim}, \ref{sec:inv-forms}, and~\ref{sec:graded} (Thms.~\ref{thm:inv-sym}, \ref{thm:ck-triangle-free}, \ref{thm:weight0}, \ref{thm:weight-neg3}, \ref{thm:weight-neg2}, \ref{thm:weight-neg1}); $\charac(k) \neq 2$ (\texttt{FieldNotTwo}) for Sections~\ref{sec:pirashvili}--\ref{sec:tower} (Pirashvili splitting, $\HL^2$, $\Hom_{\nG}(S^2\nG, \nG)$) and Mainkar's isomorphism theorem~\cite{Mainkar2015}. \\
Boundary graphs & $|V| = 0$ (vacuous \texttt{IsConnected} in Lean, guarded by nonempty / $n \ge 2$ in prose), $|V| = 1$ ($K_1$ abelian), $E = \emptyset$ ($\nG$ abelian, $\eta_B = 0$), and $K_n$ (free $2$-step nilpotent $\mathfrak{f}_n$). \\
Formalization boundary & Cochain-level characterizations, lifts, decompositions, and vanishing theorems are machine-checked in Lean~4 ($31$ audited declarations); quotient cohomology spaces, dimension formulas, and finite sweeps are proved in prose and verified in Python. \\
Companion imports~\cite{Menet2026} & Prop.~2.2 (center $\z(\nG)$), Lemma~2.4 (vicinal preorder), Prop.~2.6 (girth $\ge 5$ antichain), Thm.~3.2 \& Cor.~3.3 ($\Der_0(\nG) \cong \Inc_k(V, \vle)$), and Thms.~5.2--5.3 (centroid / connectivity analogy). \\
\bottomrule
\end{tabular}
\end{minipage}
\medskip

\section{Invariant Symmetric Bilinear Forms and Triangles}\label{sec:inv-forms}

Throughout this section, $k$ is an arbitrary field (including $\charac(k) = 2$); the restriction $\charac(k) \neq 2$ enters only in Sections~\ref{sec:pirashvili}--\ref{sec:tower}. We write $(S^2 \nG^*)^{\nG} := \Bil^{\mathrm{sym}}(\nG, k)^{\nG}$ for the space of \emph{$\nG$-invariant symmetric bilinear forms} $B : \nG \times \nG \to k$ ($B(x, y) = B(y, x)$) satisfying
\begin{equation}\label{eq:inv-form}
  B([x, z], y) + B(x, [y, z]) = 0 \qquad \text{for all } x, y, z \in \nG.
\end{equation}
Let $T(G) = \{(u, v, w) \in V^3 : u < v < w \text{ and } \{u, v\}, \{v, w\}, \{u, w\} \in E\}$ be the set of ordered triangles of $G$, with $t(G) = |T(G)|$.

For any symmetric function $S : V \times V \to k$ ($S(u, v) = S(v, u)$) and any triangle weight function $\tau : T(G) \to k$, define a signed edge--vertex coefficient $\gamma_\tau : E \times V \to k$ by
\begin{equation}\label{eq:tri-coeff}
  \gamma_\tau((u, v), w) =
  \begin{cases}
    +\tau(u, v, w) & \text{if } \{u, w\}, \{v, w\} \in E \text{ and } v < w, \\
    -\tau(u, w, v) & \text{if } \{u, w\}, \{v, w\} \in E \text{ and } u < w < v, \\
    +\tau(w, u, v) & \text{if } \{u, w\}, \{v, w\} \in E \text{ and } w < u, \\
    0 & \text{otherwise},
  \end{cases}
\end{equation}
and define a symmetric bilinear form $B_{S, \tau} \in \Bil^{\mathrm{sym}}(\nG, k)$ on basis elements by
\[
  B_{S, \tau}(v_u, v_v) = S(u, v), \qquad
  B_{S, \tau}(e, v_w) = B_{S, \tau}(v_w, e) = \gamma_\tau(e, w), \qquad
  B_{S, \tau}(e_1, e_2) = 0.
\]

\begin{theorem}[Invariant Symmetric Bilinear Forms of $\nG$]\label{thm:inv-sym}
Let $k$ be an arbitrary field (including $\charac(k) = 2$). For every finite simple graph $G = (V, E)$, the map $(S, \tau) \mapsto B_{S, \tau}$ is a $k$-linear isomorphism
\[
  \Bil^{\mathrm{sym}}(V_k, k) \oplus k^{T(G)} \;\xrightarrow{\;\sim\;}\; (S^2 \nG^*)^{\nG} := \Bil^{\mathrm{sym}}(\nG, k)^{\nG}.
\]
In particular, over every field $k$,
\[
  \dim_k (S^2 \nG^*)^{\nG} = \binom{n+1}{2} + t(G).
\]
\end{theorem}

\begin{proof}
\emph{Strategy.} We verify both directions without dividing by~$2$. First, because $E_k$ is central and $B_{S, \tau}$ vanishes on $E_k \times E_k$, checking $\nG$-invariance of $B_{S, \tau}$ reduces to vertex triples, where the signed coefficients $\gamma_\tau$ cancel pairwise on every triangle and vanish off triangles. Conversely, evaluating~\eqref{eq:inv-form} on basis triples forces any $B \in (S^2 \nG^*)^{\nG}$ to vanish on $E_k \times E_k$ and on non-triangle edge--vertex pairs, while tying the three edge--vertex evaluations on each triangle $(p, q, r) \in T(G)$ to a single scalar $\tau(p, q, r)$.

\emph{(1) Every $B_{S, \tau}$ is invariant.} By bilinearity, $[\nG, E_k] = 0$, and $B_{S, \tau}(E_k, E_k) = 0$, the invariance identity~\eqref{eq:inv-form} holds whenever $x$, $y$, or $z$ lies in $E_k$ (if $z \in E_k$, both brackets vanish; if $y \in E_k$, $[y, z] = 0$ and $[x, z] \in E_k$, so $B_{S, \tau}([x, z], y) = 0$; symmetrically if $x \in E_k$). Thus it suffices to check~\eqref{eq:inv-form} on vertex basis triples $(v_a, v_b, v_c)$:
\[
  B_{S, \tau}([v_a, v_c], v_b) + B_{S, \tau}(v_a, [v_b, v_c]) = 0.
\]
If $\{a, b, c\}$ does not form a triangle in $G$, then either $\{a, c\} \notin E$ or $\{b, c\} \notin E$ (forcing the corresponding bracket to vanish), or $\{a, b\} \notin E$ (forcing $\gamma_\tau$ to vanish on both terms because the missing edge precludes a triangle). When $\{a, b, c\}$ is a triangle with sorted vertices $p < q < r$ and $\tau = \tau(p, q, r)$, by the $(a, b)$-symmetry of~\eqref{eq:inv-form} there are only three cases according to $c \in \{p, q, r\}$:
\begin{itemize}[nosep,leftmargin=1.5em]
  \item $c = p$ ($\{a, b\} = \{q, r\}$): $-B_{S,\tau}(e_{pq}, v_r) - B_{S,\tau}(v_q, e_{pr}) = -\tau - (-\tau) = 0$;
  \item $c = q$ ($\{a, b\} = \{p, r\}$): $B_{S,\tau}(e_{pq}, v_r) - B_{S,\tau}(v_p, e_{qr}) = \tau - \tau = 0$;
  \item $c = r$ ($\{a, b\} = \{p, q\}$): $B_{S,\tau}(e_{pr}, v_q) + B_{S,\tau}(v_p, e_{qr}) = -\tau + \tau = 0$.
\end{itemize}
Hence $B_{S, \tau}$ is $\nG$-invariant.

\emph{(2) Every $B \in (S^2 \nG^*)^{\nG}$ has the form $B_{S, \tau}$.} Let $B \in (S^2 \nG^*)^{\nG}$.
First, for any two edges $e_1 = (u, v)$ and $e_2$, substituting $x = v_u$, $y = e_2$, $z = v_v$ into~\eqref{eq:inv-form} gives $B(e_1, e_2) + B(v_u, [e_2, v_v]) = 0$, so $B(e_1, e_2) = 0$.

Second, let $e = (u, v) \in E$ and $w \in V$.
\begin{itemize}[nosep,leftmargin=1.5em]
  \item If $\{u, w\} \notin E$ (which includes $w = u$, since $G$ is simple and $[v_u, v_u] = 0$ by strict alternation), setting $(x, y, z) = (v_v, v_w, v_u)$ in~\eqref{eq:inv-form} gives $[v_v, v_u] = -e$ and $[v_w, v_u] = 0$, so $-B(e, v_w) = 0$, hence $B(e, v_w) = 0$. Symmetrically, if $\{v, w\} \notin E$ (including $w = v$), setting $(x, y, z) = (v_u, v_w, v_v)$ gives $B(e, v_w) = 0$.
  \item If $\{u, w\}, \{v, w\} \in E$, then $\{u, v, w\}$ is a triangle with sorted vertices $p < q < r$. Define $\tau(p, q, r) = B(e_{pq}, v_r)$. Applying~\eqref{eq:inv-form} to $(v_p, v_r, v_q)$ gives $B(e_{pq}, v_r) + B(v_p, -e_{qr}) = 0$, so $B(e_{qr}, v_p) = +\tau(p, q, r)$; applying~\eqref{eq:inv-form} to $(v_q, v_r, v_p)$ gives $B(-e_{pq}, v_r) + B(v_q, -e_{pr}) = 0$, so $B(e_{pr}, v_q) = -\tau(p, q, r)$.
\end{itemize}
Hence $B(e, v_w) = \gamma_\tau(e, w)$ for all $e \in E$ and $w \in V$. Taking $S(u, v) = B(v_u, v_v)$ gives $B = B_{S, \tau}$. Injectivity is immediate by evaluating $B_{S, \tau}$ on $(v_u, v_v)$ and $(e_{pq}, v_r)$ for $(p, q, r) \in T(G)$.
\end{proof}

\begin{remark}[Characteristic~$2$: Bilinear Forms vs.\ Polynomial Invariants]\label{rem:char2-fail}
Theorem~\ref{thm:inv-sym} holds in $\charac(k) = 2$ because $(S^2 \nG^*)^{\nG} = \Bil^{\mathrm{sym}}(\nG, k)^{\nG}$ consists of $\nG$-invariant symmetric \emph{bilinear forms} and the bracket is strictly alternating ($[v_u, v_u] = 0$). On the single-edge Heisenberg algebra $\mathfrak{n}_{K_2} = \mathfrak{h}_1$ ($[v_1, v_2] = e$), bilinear invariance gives $B(e, e) = B([v_1, v_2], e) + B(v_1, [e, v_2]) = 0$ and $-B(e, v_1) \allowbreak= B([v_2, v_1], v_1) + B(v_2, [v_1, v_1]) = 0$ (no division by~$2$), giving $\dim_{\mathbb{F}_2}(S^2 \mathfrak{n}_{K_2}^*)^{\mathfrak{n}_{K_2}} = \binom{3}{2} + 0 = 3$. By contrast, in the degree-$2$ polynomial algebra $S^2(\mathfrak{n}_{K_2}^*)$ under the derivation action $z \cdot (fg) = (z \cdot f)g + f(z \cdot g)$, the square $(e^*)^2$ is killed in characteristic~$2$, raising the invariant polynomial dimension to $4$ over $\mathbb{F}_2$. The hypothesis $\charac(k) \neq 2$ first becomes essential in Sections~\ref{sec:pirashvili}--\ref{sec:tower}, which remain untreated in characteristic~$2$ because $\operatorname{Alt}^2 \subseteq \operatorname{Sym}^2$ breaks the canonical splitting $\CL^2 = \CCE^2 \oplus \Hom_k(S^2 \nG, M)$ (and the polarization step in Proposition~\ref{prop:h0rel-zl20}(i) divides by~$2$).
\end{remark}

Recall that for any Lie algebra $\g$, the \emph{Cartan--Koszul map} sends $B \in (S^2 \g^*)^{\g}$ to the alternating $3$-cocycle $\Theta(B) \in \ZCE^3(\g, k)$ given by $\Theta(B)(x, y, z) = B([x, y], z)$. On the single-edge Heisenberg algebra $\mathfrak{n}_{K_2}$ of Remark~\ref{rem:char2-fail}, every invariant form $B \in (S^2\mathfrak{n}_{K_2}^*)^{\mathfrak{n}_{K_2}}$ vanishes on $E_k \times \mathfrak{n}_{K_2}$, forcing $\Theta(B) \equiv 0$. By contrast, on the triangle graph $K_3$ with vertices $v_1 < v_2 < v_3$, the triangle-supported form $B_{0, 1}$ satisfies $\Theta(B_{0, 1})(v_1, v_2, v_3) = B_{0, 1}(e_{12}, v_3) = 1 \neq 0$; the next theorem shows that triangles are the sole obstruction to $\Theta \equiv 0$.

\begin{theorem}[Triangle-Free Criterion for the Cartan--Koszul Map]\label{thm:ck-triangle-free}
Let $k$ be an arbitrary field (including $\charac(k) = 2$). For a finite simple graph $G$, the cochain-level Cartan--Koszul map $\Theta : (S^2 \nG^*)^{\nG} \to \ZCE^3(\nG, k)$ vanishes identically if and only if $G$ is triangle-free.
\end{theorem}

\begin{proof}
By Theorem~\ref{thm:inv-sym}, any $B \in (S^2\nG^*)^{\nG}$ has the form $B_{S, \tau}$. Since $[\nG, \nG] = E_k$ and $B_{S, \tau}(E_k, E_k) = 0$, we have $\Theta(B_{S, \tau})(x, y, z) = B_{S, \tau}([x, y], z)$, which is completely determined by its values on vertex triples: $\Theta(B_{S, \tau})(v_u, v_v, v_w) = \gamma_\tau(e_{uv}, w)$ for $u < v$ with $\{u, v\} \in E$, and $0$ if $\{u, v\} \notin E$. If $G$ is triangle-free, then $\gamma_\tau \equiv 0$, so $\Theta \equiv 0$. Conversely, if $(u, v, w) \in T(G)$ is an ordered triangle, choosing $S = 0$ and $\tau \equiv 1$ gives $\Theta(B_{0, 1})(v_u, v_v, v_w) = B_{0, 1}(e_{uv}, v_w) = 1 \neq 0$.
\end{proof}

\section{Pirashvili Relative Cohomology and Universal Splitting}\label{sec:pirashvili}

Throughout Sections~\ref{sec:pirashvili}--\ref{sec:tower}, we assume $\charac(k) \neq 2$. We now determine Pirashvili's relative cohomology $\Hrel^0(\nG, \nG)$ and symmetric Leibniz $2$-cocycles $\ZL^2_0(\nG, \nG)$, and prove that Pirashvili's connecting map $\delta : \Hrel^0 \to \HCE^3$ vanishes identically for \emph{every} graph $G$, even though the Cartan--Koszul cochains $\Theta(B)$ are nonzero whenever $G$ contains triangles.

\begin{proposition}[Identification of $\Hrel^0(\nG, \nG)$ and $\ZL^2_0(\nG, \nG)$]\label{prop:h0rel-zl20}
Assume $\charac(k) \neq 2$. For any finite simple graph $G$:
\begin{enumerate}[label=(\roman*),nosep,leftmargin=1.6em]
  \item A symmetric bilinear map $\psi \in \Hom_k(S^2 \nG, \nG)$ lies in $\Hrel^0(\nG, \nG)$ (i.e., $d^2\psi \in \CCE^3(\nG, \nG)$) if and only if $\psi$ is central-valued ($\psi(x, y) \in \z(\nG)$ for all $x, y$) and $\nG$-invariant ($\psi([x, z], y) + \psi(x, [y, z]) = 0$). In this case,
  \begin{equation}\label{eq:d2-h0rel}
    (d^2\psi)(x, y, z) = -\psi(x, [y, z]).
  \end{equation}
  Hence $\Hrel^0(\nG, \nG) = \Hom_{\nG}(S^2 \nG, \z(\nG)) \cong (S^2\nG^*)^{\nG} \otimes \z(\nG)$ has dimension
  \[
    \dim_k \Hrel^0(\nG, \nG) = \Big(\binom{n+1}{2} + t(G)\Big)\dim_k \z(\nG).
  \]
  \item A symmetric bilinear map $\psi$ is a Leibniz $2$-cocycle ($\psi \in \ZL^2_0(\nG, \nG)$) if and only if $\psi$ is central-valued and vanishes whenever one argument lies in $[\nG, \nG] = E_k$. Hence $\ZL^2_0(\nG, \nG) \cong S^2 V_k^* \otimes \z(\nG)$ has dimension
  \[
    \dim_k \ZL^2_0(\nG, \nG) = \binom{n+1}{2}\dim_k \z(\nG).
  \]
\end{enumerate}
\end{proposition}

\begin{proof}
\emph{Strategy.} This is the graph evaluation of the general Lie-algebraic characterization of Pirashvili~\cite{Pirashvili1994} and Fialowski--Magnin--Mandal~\cite{FialowskiMagninMandal2013}; we give the direct cochain proof (formalized verbatim in Lean~4). For (i), setting $x = y$ and $y = z$ in~\eqref{eq:d2} and polarizing (using $\charac(k) \neq 2$) forces $\psi$ to be central-valued and $\nG$-invariant, while the converse collapses~\eqref{eq:d2} directly to $-\psi(x, [y, z])$. Part (ii) then isolates the kernel of~\eqref{eq:d2-h0rel} as the forms vanishing on $\nG \times E_k$.

For (i), suppose $\psi$ is symmetric and $d^2\psi$ is completely skew-symmetric. Setting $x = y$ and $y = z$ in~\eqref{eq:d2} gives
\begin{align*}
  0 &= (d^2\psi)(x, x, z) = [x, \psi(x, z)] + [\psi(x, z), x] - [\psi(x, x), z] + \psi(x, [x, z]) + \psi([x, z], x) \\
    &= -[\psi(x, x), z] + 2\psi(x, [x, z]), \\
  0 &= (d^2\psi)(x, y, y) = [x, \psi(y, y)] + [\psi(x, y), y] - [\psi(x, y), y] + \psi([x, y], y) - \psi([x, y], y) \\
    &= [x, \psi(y, y)].
\end{align*}
Thus $\psi(y, y) \in \z(\nG)$ for all $y$; polarizing $y \mapsto y + w$ and dividing by~$2$ gives $\psi(y, w) \in \z(\nG)$ for all $y, w \in \nG$. Returning to $0 = (d^2\psi)(x, x, z)$ with $[\psi(x, x), z] = 0$ yields $2\psi(x, [x, z]) = 0$, hence $\psi(x, [x, z]) = 0$; polarizing $x \mapsto x + y$ gives $\psi(x, [y, z]) + \psi(y, [x, z]) = 0$, which by symmetry of $\psi$ is $\psi([x, z], y) + \psi(x, [y, z]) = 0$.

Conversely, if $\psi$ is symmetric, central-valued, and invariant, then the three outer bracket terms of~\eqref{eq:d2} vanish identically, $\psi([x, z], y) = -\psi(x, [y, z])$, and $\psi([x, y], z) = -\psi(x, [z, y]) = \psi(x, [y, z])$. Substituting into~\eqref{eq:d2} yields
\[
  (d^2\psi)(x, y, z) = \psi(x, [y, z]) - \psi(x, [y, z]) - \psi(x, [y, z]) = -\psi(x, [y, z]),
\]
which is skew-symmetric in $(y, z)$ and, by invariance, also skew-symmetric in $(x, y)$, hence in $\CCE^3(\nG, \nG)$. The dimension formula follows from Theorem~\ref{thm:inv-sym} applied coordinatewise in $\z(\nG)$.

Part (ii) follows immediately from (i) and~\eqref{eq:d2-h0rel}: a symmetric $\psi \in \Hrel^0(\nG, \nG)$ satisfies $d^2\psi = 0$ iff $\psi(x, [y, z]) = 0$ for all $x, y, z$, i.e., iff $\psi$ vanishes on $\nG \times E_k$, which by Theorem~\ref{thm:inv-sym} selects precisely the $S^2 V_k^*$ summand in each central coordinate.
\end{proof}

We now prove the central theorem of this section: although $d^2\psi = -\psi(\cdot, [\cdot, \cdot])$ can be nonzero whenever $G$ contains triangles, it is always a Chevalley--Eilenberg $3$-coboundary.

\begin{theorem}[Universal Pirashvili Splitting for Graph Lie Algebras]\label{thm:universal-splitting}
Assume $\charac(k) \neq 2$, and let $G = (V, E)$ be an arbitrary finite simple graph.
\begin{enumerate}[label=(\roman*),leftmargin=1.6em]
  \item \textbf{Adjoint coefficients:} For every $\psi \in \Hrel^0(\nG, \nG)$, define the alternating central-valued $2$-cochain $\eta = \operatorname{triangleLift}(\psi) \in \CCE^2(\nG, \nG)$ by
  \begin{equation}\label{eq:triangle-lift}
    \eta(x, y) = \sum_{e=(u,v)\in E} \sum_{\substack{w \in V \\ v < w,\; \{u,w\},\{v,w\}\in E}}
      \bigl(x_e y_w - x_w y_e\bigr)\,\psi(e, v_w).
  \end{equation}
  Then $d^2_{\mathrm{CE}}(\eta) = d^2_{\mathrm{Leib}}(\psi)$, so $\psi - \eta \in \ZL^2(\nG, \nG)$. Consequently, Pirashvili's connecting homomorphism $\delta : \Hrel^0(\nG, \nG) \to \HCE^3(\nG, \nG)$ vanishes identically for every graph $G$, yielding an explicit splitting (depending on the fixed vertex ordering $<$)
  \[
    \HL^2(\nG, \nG) \;\cong\; \HCE^2(\nG, \nG) \oplus \Hrel^0(\nG, \nG)
  \]
  and the exact dimension formula
  \[
    \dim_k \HL^2(\nG, \nG) - \dim_k \HCE^2(\nG, \nG) = \Big(\binom{n+1}{2} + t(G)\Big)\dim_k \z(\nG).
  \]
  \item \textbf{Trivial coefficients:} For every $B \in (S^2 \nG^*)^{\nG} = \Hrel^0(\nG, k)$, the scalar alternating $2$-cochain
  \[
    \eta_B(x, y) = \sum_{e=(u,v)\in E} \sum_{\substack{w \in V \\ v < w,\; (u,v,w)\in T(G)}} (x_e y_w - x_w y_e)\,B(e, v_w)
  \]
  satisfies $d^2_{\mathrm{CE}}(\eta_B) = d^2_{\mathrm{Leib}}(B)$, so $B - \eta_B \in \ZL^2(\nG, k)$. Hence $\delta : \Hrel^0(\nG, k) \to \HCE^3(\nG, k)$ vanishes identically, giving
  \begin{align*}
    \HL^2(\nG, k) &\;\cong\; \HCE^2(\nG, k) \oplus (S^2\nG^*)^{\nG}, \\
    \dim_k \HL^2(\nG, k) - \dim_k \HCE^2(\nG, k) &= \binom{n+1}{2} + t(G).
  \end{align*}
\end{enumerate}
\end{theorem}

\begin{proof}
\emph{Strategy.} For (i), because both $d^2\psi$ and $d^2\eta$ are alternating and vanish whenever an argument lies in $E_k$, checking $d^2\eta = d^2\psi$ reduces to ordered vertex triples $a < b < c$. On each such triple, the ordering condition $v < w$ in~\eqref{eq:triangle-lift} kills two of the three terms of $d^2\eta$, and $\nG$-invariance of $\psi$ matches the surviving term to $-\psi(v_a, [v_b, v_c])$. Part (ii) then follows by embedding $B$ into a single edge coordinate $e_0$ when $E \neq \emptyset$.

For (i), let $\psi \in \Hrel^0(\nG, \nG)$ and $\eta = \operatorname{triangleLift}(\psi)$. Clearly $\eta$ is bilinear, alternating ($\eta(x, x) = 0$), central-valued (since $\psi$ is central-valued), and satisfies $\eta(E_k, E_k) = 0$ and $\eta(V_k, V_k) = 0$, while on edge--vertex pairs
\[
  \eta(e, v_w) =
  \begin{cases}
    \psi(e, v_w) & \text{if } e = (u, v),\; v < w,\text{ and } \{u, w\}, \{v, w\} \in E, \\
    0 & \text{otherwise}.
  \end{cases}
\]
Because $\eta$ is central-valued,~\eqref{eq:d2} simplifies to
\[
  (d^2\eta)(x, y, z) = \eta(x, [y, z]) + \eta([x, z], y) - \eta([x, y], z).
\]
We verify $(d^2\psi)(x, y, z) = (d^2\eta)(x, y, z)$ on all basis triples. If any of $x, y, z$ lies in $E_k$, then $(d^2\psi)(x, y, z) = -\psi(x, [y, z]) = 0$ (since $\psi(E_k, E_k) = 0$ and $[E_k, \nG] = 0$), while every term of $(d^2\eta)(x, y, z)$ vanishes because $\eta(E_k, E_k) = 0$ and $[E_k, \nG] = 0$.

Since both $d^2\psi$ and $d^2\eta$ are completely skew-symmetric trilinear maps, it remains to check ordered vertex triples $a < b < c$ in $V$:
\begin{itemize}[nosep,leftmargin=1.5em]
  \item Evaluating~\eqref{eq:d2} on $(v_a, v_b, v_c)$ gives
  \[
    (d^2\eta)(v_a, v_b, v_c) = \eta(v_a, [v_b, v_c]) + \eta([v_a, v_c], v_b) - \eta([v_a, v_b], v_c).
  \]
  The first term is zero because if $\{b, c\} \in E$ then $e_{bc}$ has second endpoint $c > a$, violating $c < a$; the second term is zero because if $\{a, c\} \in E$ then $e_{ac}$ has second endpoint $c > b$, violating $c < b$.
  \item Thus $(d^2\eta)(v_a, v_b, v_c) = -\eta([v_a, v_b], v_c)$.
  \item If $(a, b, c) \in T(G)$, then $[v_a, v_b] = e_{ab}$ and $b < c$, so $(d^2\eta)(v_a, v_b, v_c) = -\psi(e_{ab}, v_c)$. By invariance of $\psi$ on $(v_a, v_c, v_b)$, $\psi([v_a, v_b], v_c) + \psi(v_a, [v_c, v_b]) = 0$, whence $\psi(e_{ab}, v_c) = \psi(v_a, [v_b, v_c])$, and therefore
  \[
    (d^2\eta)(v_a, v_b, v_c) = -\psi(v_a, [v_b, v_c]) = (d^2\psi)(v_a, v_b, v_c).
  \]
  \item If $(a, b, c) \notin T(G)$, then $\eta([v_a, v_b], v_c) = 0$, while Theorem~\ref{thm:inv-sym} applied coordinatewise to $\psi$ forces $\psi(v_a, [v_b, v_c]) = 0$ (since $\{a, b, c\}$ is not a triangle), so both sides vanish.
\end{itemize}
Thus $d^2(\psi - \eta) = 0$, so $\psi \mapsto [\psi - \operatorname{triangleLift}(\psi)] \in \HL^2(\nG, \nG)$ is an explicit right inverse to the projection $\HL^2(\nG, \nG) \to \Hrel^0(\nG, \nG)$ in~\eqref{eq:pirashvili-exact}.

For (ii), if $E = \emptyset$ then $\nG$ is abelian, $d^2_{\mathrm{Leib}} = 0$, and $\eta_B = 0$. If $E \neq \emptyset$, pick any edge $e_0 \in E$ and set $\psi = B \otimes e_0 \in \Hrel^0(\nG, \nG)$; extracting the $e_0$-coordinate of $d^2(\psi - \operatorname{triangleLift}(\psi)) = 0$ from (i) immediately yields $d^2_{\mathrm{Leib}}(B - \eta_B) = 0$.
\end{proof}

\begin{remark}[Geometric Meaning, Ordering Dependence, and $\operatorname{Aut}_{\mathrm{gr}}(\nG)$-Equivariance]
Why does every Cartan--Koszul $3$-cocycle $\omega_T$ of a triangle $T = \{u, v, w\}$ die in $\HCE^3(\nG, k)$? Because $\nG$ has an edge basis vector $e_{uv} = [v_u, v_v]$ in degree~$2$ that \emph{explicitly primitives} the wedge $v_u \wedge v_v$: the alternating $2$-cochain $e_{uv}^* \wedge v_w^*$ has Chevalley--Eilenberg coboundary $-v_u^* \wedge v_v^* \wedge v_w^*$, killing $\omega_T$ in cohomology. This contrasts sharply with semisimple Lie algebras (where the Cartan $3$-form $\langle [\cdot, \cdot], \cdot \rangle$ is nontrivial in $\HCE^3(\g, k)$) and with general $2$-step nilpotent Lie algebras whose relations mix multiple wedges inside a single central generator. More generally, whenever a $2$-step nilpotent Lie algebra $\g = V_k \oplus Z_k$ admits a basis in which every central generator $e_{ij} = [v_i, v_j]$ is the bracket of a unique pair of degree-$1$ basis vectors, the coboundary $d(e_{ij}^* \wedge v_w^*) = -v_i^* \wedge v_j^* \wedge v_w^*$ kills $\delta(B)$ for trivial coefficients, and tensoring with $\z(\g)$ yields a central-valued alternating lift killing $\delta(\psi)$ for adjoint coefficients.

The ordered section $\psi \mapsto [\psi - \operatorname{triangleLift}(\psi)]$ in~\eqref{eq:triangle-lift} (which uses the fixed vertex ordering $<$ so that it works over every field of characteristic $\neq 2$, including $\charac(k) = 3$) genuinely depends on $<$: on $G = K_3$ ($v_0 < v_1 < v_2$), changing the vertex ordering shifts $\eta$ by $\Delta = e_{01}^* \wedge v_2^* - e_{12}^* \wedge v_0^* \in \ZCE^2(\mathfrak{n}_{K_3}, k)$, which represents a nonzero class in $\HCE^2(\mathfrak{n}_{K_3}, k)$ (since $B^2_{\mathrm{CE}}(\mathfrak{n}_{K_3}, k)$ vanishes on $E_k \times V_k$), and similarly $\Delta \otimes e_{01} \notin B^2_{\mathrm{CE}}(\mathfrak{n}_{K_3}, \mathfrak{n}_{K_3})_{-1}$. Whenever $\charac(k) \notin \{2, 3\}$, averaging over the three edges of each triangle yields the explicit order-independent alternating lift
\[
  \bar{\eta}(x, y)
  \;=\; \tfrac{1}{3}\bigl(\psi(\pi_E(x), \pi_V(y)) - \psi(\pi_V(x), \pi_E(y))\bigr)
  \;=\; \tfrac{1}{3}\sum_{e \in E}\sum_{w \in V} (x_e y_w - x_w y_e)\,\psi(e, v_w),
\]
where $\pi_V : \nG \to V_k$ and $\pi_E : \nG \to E_k$ are the canonical graded projections (and analogously $\bar{\eta}_B$ for trivial coefficients). Indeed, for $x, y, z \in V_k$, invariance of $\psi$ gives $(d^2_{\mathrm{CE}}\bar{\eta})(x, y, z) = -\tfrac{1}{3}\psi(x, [y, z]) + \tfrac{1}{3}\psi([x, z], y) - \tfrac{1}{3}\psi([x, y], z) = -\psi(x, [y, z]) = (d^2_{\mathrm{Leib}}\psi)(x, y, z)$, while both sides vanish whenever any argument lies in $E_k$. Because $\pi_V$ and $\pi_E$ commute with every graded Lie automorphism, the averaged splitting $\psi \mapsto [\psi - \bar{\eta}]$ is order-independent and $\operatorname{Aut}_{\mathrm{gr}}(\nG)$-equivariant (in particular $\operatorname{Aut}(G)$-equivariant) whenever $\charac(k) \notin \{2, 3\}$; it still depends on the graded splitting $\nG = V_k \oplus E_k$ and is not claimed to be natural under arbitrary ungraded automorphisms in $\operatorname{Aut}(\nG)$.

Moreover, the condition $\charac(k) \neq 3$ is sharp for $\operatorname{Aut}(G)$-equivariant splitting. On $G = K_3$ with trivial coefficients, the triangle form $B_{0, 1}$ is $A_3$-invariant and $B^2_{\mathrm{CE}}(\mathfrak{n}_{K_3}, k)_{-3} = 0$, so any $A_3$-invariant lift $\eta$ satisfies $\eta(e_{01}, v_2) = \eta(e_{12}, v_0) = -\eta(e_{02}, v_1) = a$ for some $a \in k$, forcing $(d^2_{\mathrm{CE}}\eta)(v_0, v_1, v_2) = -3a = 0 \neq -1 = (d^2_{\mathrm{Leib}}B_{0, 1})(v_0, v_1, v_2)$ in $\charac(k) = 3$. Similarly, for adjoint coefficients on $G = K_3 \sqcup K_1$ (with isolated vertex $v_3$), the $A_3$-invariant class $\psi = B_{0, 1} \otimes v_3 \in \Hrel^0(\nG, \nG)$ has weight~$-2$, where $B^2_{\mathrm{CE}}(\nG, \nG)_{-2} = 0$, yielding the identical $-3a = -1$ obstruction in characteristic~$3$. Conceptually, this is the failure of Maschke's theorem for $A_3$ in characteristic~$3$: the short exact sequence of $k[A_3]$-modules $0 \to \HCE^2 \to \HL^2 \to \Hrel^0 \to 0$ does not split equivariantly.
\end{remark}

In~\cite{FialowskiMagninMandal2013}, Fialowski, Magnin, and Mandal decomposed $\HL^2(\g, \g) \cong \HCE^2(\g, \g) \oplus \ZL^2_0(\g, \g) \oplus C(\g)$, where $C(\g)$ measures the \emph{coupled Leibniz $2$-cocycles}, namely those $\varphi \in \ZL^2(\g, \g)$ whose symmetric and alternating parts are neither individually $2$-cocycles (equivalently, $C(\g) \cong \ker(\delta) / \ZL^2_0(\g, \g)$). Evaluating their theorem on $\nG$ via Theorem~\ref{thm:universal-splitting} yields a sharp graph-theoretic rigidity criterion.

\begin{theorem}[Triangle-Free Rigidity / Coupled-Cocycle Criterion]\label{thm:fmm-triangle}
Assume $\charac(k) \neq 2$. For every finite simple graph $G$:
\begin{enumerate}[label=(\roman*),nosep,leftmargin=1.6em]
  \item The coupled-cocycle space $C(\nG) \cong \Hrel^0(\nG, \nG) / \ZL^2_0(\nG, \nG)$ satisfies $\dim_k C(\nG) = t(G)\dim_k \z(\nG)$.
  \item Every adjoint Leibniz $2$-cocycle $\varphi \in \ZL^2(\nG, \nG)$ decomposes as $\varphi = \varphi_{\mathrm{Lie}} + \varphi_{\mathrm{sym}}$ with $\varphi_{\mathrm{Lie}} \in \ZCE^2(\nG, \nG)$ a Lie $2$-cocycle and $\varphi_{\mathrm{sym}} \in \ZL^2_0(\nG, \nG)$ a symmetric Leibniz $2$-cocycle (i.e., $C(\nG) = 0$) if and only if $G$ is triangle-free.
\end{enumerate}
\end{theorem}

\begin{proof}
Part (i) follows directly from Proposition~\ref{prop:h0rel-zl20} and Theorem~\ref{thm:universal-splitting}(i). For (ii), if $G$ is triangle-free, take any $\varphi \in \ZL^2(\nG, \nG)$ and write $\varphi = \varphi_{\mathrm{alt}} + \varphi_{\mathrm{sym}}$ with $\varphi_{\mathrm{alt}}(x, y) = \tfrac{1}{2}(\varphi(x, y) - \varphi(y, x))$ and $\varphi_{\mathrm{sym}}(x, y) = \tfrac{1}{2}(\varphi(x, y) + \varphi(y, x))$. Because $d^2\varphi = 0$ and $d^2\varphi_{\mathrm{alt}} \in \CCE^3(\nG, \nG)$, we have $d^2\varphi_{\mathrm{sym}} = -d^2\varphi_{\mathrm{alt}} \in \CCE^3(\nG, \nG)$, so $\varphi_{\mathrm{sym}} \in \Hrel^0(\nG, \nG)$. By Theorem~\ref{thm:ck-triangle-free} applied coordinatewise, $d^2\varphi_{\mathrm{sym}} = -\varphi_{\mathrm{sym}}(\cdot, [\cdot, \cdot]) = 0$, whence both $\varphi_{\mathrm{sym}} \in \ZL^2_0(\nG, \nG)$ and $\varphi_{\mathrm{alt}} \in \ZCE^2(\nG, \nG)$.

Conversely, if $(u, v, w) \in T(G)$ is an ordered triangle, set $B = B_{0, 1} \in (S^2\nG^*)^{\nG}$, $c = e_{uv} \in \z(\nG)$, $\psi = B \otimes c \in \Hrel^0(\nG, \nG)$, and $\varphi = \psi - \operatorname{triangleLift}(\psi) \in \ZL^2(\nG, \nG)$. If $\varphi = \varphi_{\mathrm{Lie}} + \varphi_{\mathrm{sym}}$ with $\varphi_{\mathrm{Lie}}$ alternating and $\varphi_{\mathrm{sym}} \in \ZL^2_0(\nG, \nG)$, symmetrizing forces $2\psi = 2\varphi_{\mathrm{sym}}$, hence $\psi = \varphi_{\mathrm{sym}} \in \ZL^2_0(\nG, \nG)$. Yet $\psi([v_u, v_v], v_w) = B(e_{uv}, v_w)\,e_{uv} = e_{uv} \neq 0$, contradicting Proposition~\ref{prop:h0rel-zl20}(ii).
\end{proof}

\section{The Two-Step Equivariant Symmetric Tower and Connectivity}\label{sec:tower}

Proposition~\ref{prop:h0rel-zl20} identified $\Hrel^0(\nG, \nG) = \Hom_{\nG}(S^2 \nG, \z(\nG))$. What happens if we drop the central-value restriction and examine the full space of $\nG$-equivariant symmetric bilinear maps
\[
  \Hom_{\nG}(S^2 \nG, \nG) = \bigl\{\Phi \in \Hom_k(S^2 \nG, \nG) : [\Phi(x, y), z] = \Phi([x, z], y) + \Phi(x, [y, z]) \;\;\forall x, y, z\bigr\}?
\]
Unlike central-valued maps, non-central equivariant maps already arise on the $3$-dimensional Heisenberg algebra $\mathfrak{h}_1 = \mathfrak{n}_{K_2}$: the map $\kappa_\lambda(x, y) = \lambda(x)\,y + \lambda(y)\,x$ (for $\lambda \in V_k^*$) satisfies $[\kappa_\lambda(x, y), z] = \lambda(x)[y, z] + \lambda(y)[x, z] = \kappa_\lambda([x, z], y) + \kappa_\lambda(x, [y, z])$ (since $\lambda(E_k) = 0$). Thus $\kappa_\lambda \in \Hom_{\mathfrak{h}_1}(S^2 \mathfrak{h}_1, \mathfrak{h}_1)$, yet $\kappa_\lambda$ is \emph{not} central-valued (it has weight~$-1$) and does \emph{not} lie in $\Hrel^0(\mathfrak{h}_1, \mathfrak{h}_1)$: expanding~\eqref{eq:d2} gives $(d^2\kappa_\lambda)(x, y, z) = -\lambda(x)[y, z] + \lambda(y)[x, z] + \lambda(z)[x, y]$, so $\CCE^3(\mathfrak{h}_1, \mathfrak{h}_1)_{-1} = 0$ while $(d^2\kappa_\lambda)(x, y, y) = 2\lambda(y)[x, y] \neq 0$ (failing skew-symmetry in $(y, z)$).

Although the full equivariant space $\Hom_{\nG}(S^2\nG, \nG)$ sits outside Pirashvili's exact sequence~\eqref{eq:pirashvili-exact}, these non-central equivariant symmetric maps form the top layer of a \emph{two-step tower} that provides the natural degree-$2$ counterpart to the centroid and linear commuting maps of~\cite{Menet2026}.

Let $C_1, \dots, C_{c_{\ge 2}}$ denote the connected components of $G$ containing at least one edge (the \emph{nontrivial components} of $G$). For each nontrivial component $C$ and each linear form $\lambda \in V_k^*$ (extended to $\nG$ by $\lambda(E_k) = 0$), let $\pi_C : \nG \to \nG$ be the coordinate projection onto the ideal $\mathfrak{n}_C = V(C)_k \oplus E(C)_k$, and define $\kappa_{\lambda, C} \in \Hom_k(S^2 \nG, \nG)$ by
\begin{equation}\label{eq:kappa-def}
  \kappa_{\lambda, C}(x, y) = \lambda(x)\,\pi_C(y) + \lambda(y)\,\pi_C(x).
\end{equation}
Equivalently, call a table $L : V \times V \to k$ \emph{edge-constant} if $L(w_1, u) = L(w_2, u)$ for every edge $\{w_1, w_2\} \in E$ and every $u \in V$, and define $\kappa_L \in \Hom_k(S^2 \nG, \nG)$ by
\begin{align*}
  \kappa_L(x, y)_w &= \Bigl(\sum_{u \in V} L(w, u) x_u\Bigr) y_w + \Bigl(\sum_{u \in V} L(w, u) y_u\Bigr) x_w && (w \in V), \\
  \kappa_L(x, y)_e &= \Bigl(\sum_{u \in V} L(a, u) x_u\Bigr) y_e + \Bigl(\sum_{u \in V} L(a, u) y_u\Bigr) x_e && \bigl(e = (a, b) \in E\bigr),
\end{align*}
where for isolated vertices $w \in I$ we normalize $L(w, u) = 0$ (since the $w$-coordinate of $\kappa_L$ lies in $\z(\nG)$ anyway). Let $\mathcal{K}(G) = \operatorname{span}_k\{\kappa_{\lambda, C} : \lambda \in V_k^*,\; C \text{ nontrivial component of } G\}$.

\begin{theorem}[Classification of $\Hom_{\nG}(S^2 \nG, \nG)$]\label{thm:equiv-sym-decomp}
Assume $\charac(k) \neq 2$. For every finite simple graph $G = (V, E)$:
\begin{enumerate}[label=(\roman*),nosep,leftmargin=1.6em]
  \item Every $\kappa_L$ with $L$ edge-constant lies in $\Hom_{\nG}(S^2 \nG, \nG)$.
  \item Conversely, every $\Phi \in \Hom_{\nG}(S^2 \nG, \nG)$ decomposes uniquely as $\Phi = \Psi + \kappa$ with $\Psi \in \Hrel^0(\nG, \nG)$ and $\kappa \in \mathcal{K}(G)$.
\end{enumerate}
Hence $\Hom_{\nG}(S^2 \nG, \nG) = \Hrel^0(\nG, \nG) \oplus \mathcal{K}(G)$ and
\[
  \dim_k \Hom_{\nG}(S^2 \nG, \nG) = \Big(\binom{n+1}{2} + t(G)\Big)\dim_k \z(\nG) + n \cdot c_{\ge 2}(G).
\]
\end{theorem}

\begin{proof}
\emph{Strategy.} For (i), edge-constancy of $L$ lets us factor out the vertex linear form on each edge coordinate and check equivariance directly. For (ii), we determine the non-isolated vertex coordinates of an arbitrary $\Phi \in \Hom_{\nG}(S^2 \nG, \nG)$ block by block: equivariance kills the edge--edge and edge--vertex blocks, and a cyclic elimination identity kills off-diagonal vertex--vertex entries while forcing the remaining coefficients $L_\Phi$ to be edge-constant. Subtracting $\kappa_{L_\Phi}$ then leaves a central-valued map $\Psi \in \Hrel^0(\nG, \nG)$, and evaluating on non-isolated vertices proves that $\Hrel^0(\nG, \nG) \cap \mathcal{K}(G) = 0$.

For (i), let $L$ be edge-constant and check equivariance on each edge coordinate $e = (a, b) \in E$. Because $L(a, u) = L(b, u)$ for every $u \in V$, writing $\lambda_e(x) = \sum_{u \in V} L(a, u) x_u$ gives
\begin{align*}
  [\kappa_L(x, y), z]_e &= \kappa_L(x, y)_a z_b - \kappa_L(x, y)_b z_a \\
  &= \lambda_e(x)(y_a z_b - y_b z_a) + \lambda_e(y)(x_a z_b - x_b z_a) \\
  &= \lambda_e(x)[y, z]_e + \lambda_e(y)[x, z]_e = \kappa_L([x, z], y)_e + \kappa_L(x, [y, z])_e,
\end{align*}
since $[x, z]$ and $[y, z]$ have zero vertex coordinates. Vertex coordinates of $[\kappa_L(x, y), z]$ and $\kappa_L([x, z], y) + \kappa_L(x, [y, z])$ are both zero. Thus $\kappa_L \in \Hom_{\nG}(S^2 \nG, \nG)$.

For (ii), let $\Phi \in \Hom_{\nG}(S^2 \nG, \nG)$. We determine the non-isolated vertex coordinates of $\Phi$ on all four basis blocks:
\begin{enumerate}[label=\arabic*.,leftmargin=1.6em]
  \item \emph{Edge--edge block:} For $e_1 = (a, b)$ and $e_2 \in E$, equivariance on $(v_a, e_2, v_b)$ gives $[\Phi(v_a, e_2), v_b] = \Phi(e_1, e_2) + 0 \in E_k$, so $\Phi(e_1, e_2)_w = 0$ for every $w \in V$.
  \item \emph{Edge--vertex block:} Let $e_0 \in E$, $a \in V$, and $b \in V$ be non-isolated, with neighbor $z \in N_G(b)$. First assume $b \neq a$. If $z = a$, equivariance on $(e_0, v_z, v_z)$ gives $[\Phi(e_0, v_z), v_z] = 0$; projecting onto the edge $\{b, z\}$ yields $\pm\Phi(e_0, v_z)_b = 0$. If $z \neq a$, adding the equivariance identities on $(e_0, v_a, v_z)$ and $(e_0, v_z, v_a)$ cancels the right-hand side by antisymmetry of the bracket:
  \[
    [\Phi(e_0, v_a), v_z] + [\Phi(e_0, v_z), v_a] = \Phi(e_0, [v_a, v_z]) + \Phi(e_0, [v_z, v_a]) = 0.
  \]
  Because $a \notin \{b, z\}$, the $\{b, z\}$-coordinate of $[\Phi(e_0, v_z), v_a]$ is $0$, leaving $\pm \Phi(e_0, v_a)_b = 0$. Finally, for $b = a$ (still non-isolated), write $e_0 = (p, q)$. If $a = p$, equivariance on $(v_q, v_a, v_p)$ gives $[\Phi(v_q, v_a), v_p] = -\Phi(e_0, v_a) + 0$, whose $a$-coordinate is $0 = -\Phi(e_0, v_a)_a$. If $a \neq p$, equivariance on $(v_p, v_a, v_q)$ gives $0 = \Phi(e_0, v_a)_a + \Phi(v_p, [v_a, v_q])_a$; the second term vanishes by symmetry of $\Phi$ and the $b \neq a$ case (since $a \neq p$), forcing $\Phi(e_0, v_a)_a = 0$.
  \item \emph{Vertex--vertex block and cyclic elimination:} Summing the equivariance identities on $(x, y, z)$, $(x, z, y)$, and $(y, z, x)$ cancels all six terms on the right pairwise, yielding the \emph{cyclic elimination identity}
  \begin{equation}\label{eq:cyclic-elim}
    [\Phi(x, y), z] + [\Phi(x, z), y] + [\Phi(y, z), x] = 0 \qquad (\forall\, x, y, z \in \nG),
  \end{equation}
  and in particular $2[\Phi(x, y), y] + [\Phi(y, y), x] = 0$, while equivariance on $(x, x, x)$ directly gives $[\Phi(x, x), x] = \Phi([x, x], x) + \Phi(x, [x, x]) = 0$ (without dividing by~$3$).
  Let $w \in V$ be non-isolated, pick $z \in N_G(w)$, and let $u, v \in V$ with $w \notin \{u, v\}$; projecting onto the edge $\{w, z\}$ yields $\Phi(v_u, v_v)_w = 0$ in all three cases: if $z \notin \{u, v\}$, then~\eqref{eq:cyclic-elim} on $(v_u, v_v, v_z)$ kills the brackets with $v_u$ and $v_v$ on $\{w, z\}$; if $z = u \neq v$ (and symmetrically $z = v \neq u$), then $2[\Phi(v_v, v_z), v_z] + [\Phi(v_z, v_z), v_v] = 0$ kills the second term on $\{w, z\}$ and dividing by~$2$ gives $\Phi(v_u, v_v)_w = 0$; and if $z = u = v$, then $[\Phi(v_z, v_z), v_z] = 0$ directly gives $\pm\Phi(v_z, v_z)_w = 0$.
  \item \emph{Edge-constancy of the table $L_\Phi$:} Define $L_\Phi : V \times V \to k$ by
  \[
    L_\Phi(u, v) =
    \begin{cases}
      \tfrac{1}{2}\,\Phi(v_u, v_u)_u & \text{if } u = v, \\
      \Phi(v_u, v_v)_u & \text{if } u \neq v,
    \end{cases}
  \]
  and set $L_\Phi(u, v) = 0$ on isolated vertices $u \in I$. For any oriented edge $e = (a, b) \in E$ and any $v \in V$:
  \begin{itemize}[nosep,leftmargin=1.4em]
    \item If $v = a$, projecting $2[\Phi(v_b, v_a), v_a] + [\Phi(v_a, v_a), v_b] = 0$ onto $e$ gives $-2\Phi(v_b, v_a)_b + \Phi(v_a, v_a)_a = 0$, so $L_\Phi(a, a) = \tfrac{1}{2}\Phi(v_a, v_a)_a = \Phi(v_b, v_a)_b = L_\Phi(b, a)$.
    \item If $v = b$, symmetrically $L_\Phi(a, b) = L_\Phi(b, b)$.
    \item If $v \notin \{a, b\}$, projecting~\eqref{eq:cyclic-elim} on $(v_a, v_b, v_v)$ onto $e$ kills $[\Phi(v_a, v_b), v_v]_e$ and gives $\Phi(v_a, v_v)_a - \Phi(v_b, v_v)_b = 0$, so $L_\Phi(a, v) = L_\Phi(b, v)$.
  \end{itemize}
  Thus $L_\Phi$ is constant on every connected component of $G$, so $\kappa = \kappa_{L_\Phi} \in \mathcal{K}(G)$ lies in $\Hom_{\nG}(S^2 \nG, \nG)$ by (i).
\end{enumerate}
Set $\Psi = \Phi - \kappa_{L_\Phi} \in \Hom_{\nG}(S^2 \nG, \nG)$. By construction, on every basis pair and every non-isolated vertex $w \in V$, $\Psi(\cdot, \cdot)_w = 0$. Therefore $\Psi$ is central-valued, so $[\Psi(x, y), z] = 0$ and equivariance reduces to $\Psi([x, z], y) + \Psi(x, [y, z]) = 0$; by Proposition~\ref{prop:h0rel-zl20}(i), $\Psi \in \Hrel^0(\nG, \nG)$.

Finally, $\Hrel^0(\nG, \nG) \cap \mathcal{K}(G) = 0$: if $\kappa_L$ is central-valued and normalized to $0$ on $I$, then for every non-isolated $w \in V$ we have $0 = \kappa_L(v_w, v_w)_w = 2 L(w, w)$ (giving $L(w, w) = 0$) and for $u \neq w$, $0 = \kappa_L(v_w, v_u)_w = L(w, u)$, whence $L \equiv 0$. Since an edge-constant table supported on non-isolated vertices is freely determined by choosing one linear form $\lambda_C \in V_k^*$ for each of the $c_{\ge 2}(G)$ nontrivial components $C$, we have $\dim_k \mathcal{K}(G) = n \cdot c_{\ge 2}(G)$.
\end{proof}

\begin{corollary}[The Two-Step Equivariant Symmetric Tower]\label{cor:tower}
Assume $\charac(k) \neq 2$. Every finite simple graph $G$ induces the canonical nested chain
\[
  \ZL^2_0(\nG, \nG) \;\subseteq\; \Hrel^0(\nG, \nG) \;\subseteq\; \Hom_{\nG}(S^2 \nG, \nG),
\]
whose successive quotients isolate triangles and nontrivial connected components respectively:
\begin{align*}
  \Hrel^0(\nG, \nG) / \ZL^2_0(\nG, \nG) &\;\cong\; k^{T(G)} \otimes \z(\nG) && \bigl(\dim = t(G)\dim_k \z(\nG)\bigr), \\
  \Hom_{\nG}(S^2 \nG, \nG) / \Hrel^0(\nG, \nG) &\;\cong\; \mathcal{K}(G) && \bigl(\dim = n \cdot c_{\ge 2}(G)\bigr).
\end{align*}
\end{corollary}

Call $\Phi \in \Hom_{\nG}(S^2 \nG, \nG)$ \emph{standard} if there exists a single global linear form $\lambda \in V_k^*$ such that $\Phi(x, y) - (\lambda(x) y + \lambda(y) x) \in \z(\nG)$ for all $x, y \in \nG$ (the exact degree-$2$ analogue of a standard linear commuting map $f(x) - c x \in \z(\nG)$ in~\cite{Menet2026}).

\begin{theorem}[Connectivity Equivalence for $\Hom_{\nG}(S^2 \nG, \nG)$]\label{thm:equiv-connected}
Assume $\charac(k) \neq 2$, and let $G$ be a nonempty finite simple graph with no isolated vertices. Then $G$ is connected if and only if every $\Phi \in \Hom_{\nG}(S^2 \nG, \nG)$ is standard.
\end{theorem}

\begin{proof}
Since $G$ is nonempty and has no isolated vertices, $n \ge 2$. If $G$ is connected, any edge-constant table $L_\Phi$ is constant across all vertices $w \in V$: $L_\Phi(w, v) = \lambda(v)$ for a single linear form $\lambda \in V_k^*$, so $\Phi - \kappa_\lambda \in \Hrel^0(\nG, \nG)$ is central-valued by Theorem~\ref{thm:equiv-sym-decomp}. Conversely, if $G$ is disconnected, pick vertices $u, v \in V$ in distinct components and define the edge-constant table $L(w, z) = 1$ if $w$ is reachable from $u$ and $0$ otherwise. Then $\Phi = \kappa_L \in \Hom_{\nG}(S^2 \nG, \nG)$ by Theorem~\ref{thm:equiv-sym-decomp}(i). If $\Phi - \kappa_\lambda$ were central-valued, evaluating at $(v_u, v_v)$ on vertex $v$ (non-isolated) gives $0 - \lambda(u) = 0$ (so $\lambda(u) = 0$), while evaluating at $(v_u, v_u)$ on vertex $u$ (non-isolated) gives $0 = 2 L(u, u) - 2\lambda(u) = 2$, contradicting $\charac(k) \neq 2$.
\end{proof}

\section{Characteristic-Free Graded Adjoint Lie Cohomology}\label{sec:graded}

We now drop the restriction $\charac(k) \neq 2$: every theorem in this section holds over an \textbf{arbitrary field $k$} (including $\charac(k) = 2$), using the alternating definition $\varphi(x, x) = 0$ for $\CCE^2(\nG, \nG)$.

\subsection{\texorpdfstring{Weight $0$: $2$-Step Deformations and the Vicinal Preorder}{Weight 0: 2-Step Deformations and the Vicinal Preorder}}

A weight-$0$ alternating $2$-cochain $\varphi \in \CCE^2(\nG, \nG)_0$ is a map $\Lambda^2 V_k \to E_k$ (vanishing whenever either argument is in $E_k$ and having zero vertex component). Infinitesimal weight-$0$ deformations correspond precisely to deformations of $\nG$ staying within the class of $\mathbb{Z}$-graded $2$-step nilpotent Lie algebras on $V_k \oplus E_k$.

\begin{theorem}[Weight-$0$ Adjoint Lie Cohomology via the Vicinal Preorder]\label{thm:weight0}
Let $k$ be an arbitrary field and $G = (V, E)$ a finite simple graph.
\begin{enumerate}[label=(\roman*),nosep,leftmargin=1.6em]
  \item Every weight-$0$ alternating $2$-cochain $\varphi \in \CCE^2(\nG, \nG)_0$ satisfies $d^2\varphi = 0$ identically; hence $\ZCE^2(\nG, \nG)_0 = \CCE^2(\nG, \nG)_0 \cong \Lambda^2 V_k^* \otimes E_k$.
  \item A weight-$0$ endomorphism $f \in \CCE^1(\nG, \nG)_0 = \End_k(V_k) \oplus \End_k(E_k)$ lies in $\ker(d^1_0)$ if and only if $f \in \Der_0(\nG)$, if and only if $f|_{V_k} \in \Inc_k(V, \vle)$ and $f|_{E_k} = \widehat{f|_{V_k}}$.
\end{enumerate}
Consequently, over every field $k$,
\begin{equation}\label{eq:weight0-dim}
  \dim_k \HCE^2(\nG, \nG)_0 = \binom{n}{2}\,m - n^2 - m^2 + |\vle|.
\end{equation}
\end{theorem}

\begin{proof}
For (i), since $\varphi$ takes values in $E_k \subseteq \z(\nG)$, all three outer bracket terms in~\eqref{eq:d2} vanish; since $\varphi$ vanishes whenever either argument lies in $[\nG, \nG] = E_k$, all three inner terms of~\eqref{eq:d2} vanish as well. Hence $d^2\varphi = 0$.

For (ii), the condition $d^1 f = 0$ is the derivation identity $f([x, y]) = [f(x), y] + [x, f(y)]$, so $\ker(d^1_0) = \Der_0(\nG)$. Write $A = f|_{V_k} \in \End_k(V_k)$ and $F = f|_{E_k} \in \End_k(E_k)$, and recall the induced operator $\widehat{A}(e_{uv}) = [A(v_u), v_v] + [v_u, A(v_v)]$. Evaluating $f([v_u, v_v]) = [A(v_u), v_v] + [v_u, A(v_v)]$ on adjacent pairs $\{u, v\} \in E$ fixes $F = \widehat{A}$ uniquely, while on non-adjacent pairs $\{u, v\} \notin E$ it demands $[A(v_u), v_v] + [v_u, A(v_v)] = 0$.

To identify the admissible vertex maps $A$, suppose first that $w \nvle u$ and pick $v \in N_G(w)$ with $v \neq u$ and $\{u, v\} \notin E$; projecting $[A(v_u), v_v] + [v_u, A(v_v)] = 0$ onto the edge $\{w, v\}$ kills the second bracket (since $u \notin \{w, v\}$) and forces $\pm A_{w, u} = 0$. Conversely, if $A \in \Inc_k(V, \vle)$ and $F = \widehat{A}$, then for every non-adjacent pair $u \neq v$ and every edge $e' = (a, b)$, each of the four terms in $([A(v_u), v_v] + [v_u, A(v_v)])_{e'}$ pairs a Kronecker delta with an entry $A_{a, u}$, $A_{b, u}$, $A_{b, v}$, or $A_{a, v}$ that vanishes because $\{u, v\} \notin E$ precludes the corresponding vicinal relation (for $u = v$, $[A(v_u), v_u] + [v_u, A(v_u)] = 0$ by antisymmetry). Hence $\ker(d^1_0) = \Der_0(\nG) \cong \Inc_k(V, \vle)$ over every field $k$ (cf.~\cite[Theorem~3.2]{Menet2026}).

By rank--nullity on $d^1_0 : \End_k(V_k) \oplus \End_k(E_k) \to \Lambda^2 V_k^* \otimes E_k$, we obtain $\dim_k B^2_{\mathrm{CE}}(\nG, \nG)_0 = (n^2 + m^2) - |\vle|$, and subtracting from $\dim_k \ZCE^2(\nG, \nG)_0 = \binom{n}{2} m$ gives~\eqref{eq:weight0-dim}.
\end{proof}

\begin{remark}[Free $2$-Step Rigidity]
For the complete graph $G = K_n$, $\mathfrak{n}_{K_n}$ is the free $2$-step nilpotent Lie algebra on $n$ generators, with $m = \binom{n}{2}$ and $|\preceq_{K_n}| = n^2$. Equation~\eqref{eq:weight0-dim} immediately evaluates to $\binom{n}{2}^2 - n^2 - \binom{n}{2}^2 + n^2 = 0$, confirming the classical graded $2$-step rigidity $\HCE^2(\mathfrak{n}_{K_n}, \mathfrak{n}_{K_n})_0 = 0$ in every characteristic.
\end{remark}

\paragraph{Remark (Infinitesimal vs.\ integrated deformations).}
Every weight-$0$ cocycle $\varphi$ in $\CCE^2(\nG, \nG)_0$ integrates trivially along the linear family $[\cdot, \cdot]_t = [\cdot, \cdot] + t\varphi$ (which remains $2$-step nilpotent with $E_k$ central for all $t$), and $\HCE^2(\nG, \nG)_0$ is the cokernel of the differential of the orbit map of $\mathrm{GL}(V_k) \times \mathrm{GL}(E_k)$ on $\Hom_k(\Lambda^2 V_k, E_k)$ (the orbit normal space in $\charac(k) = 0$). By contrast, integrating negative-weight classes encounters genuine obstructions in $\HCE^3(\nG, \nG)$ (for instance, the Gerstenhaber square of a weight-$-1$ class lies in weight~$-2$).

\subsection{\texorpdfstring{Universal Weight-$-3$ Vanishing}{Universal Weight -3 Vanishing}}

A weight-$-3$ alternating $2$-cochain $\varphi \in \CCE^2(\nG, \nG)_{-3}$ maps $\Lambda^2 E_k \to V_k$ and vanishes whenever either argument is in $V_k$.

\begin{theorem}[Universal Weight-$-3$ Vanishing]\label{thm:weight-neg3}
Over an arbitrary field $k$ (including $\charac(k) = 2$), for every finite simple graph $G$, every alternating weight-$-3$ Lie $2$-cocycle of $\nG$ is identically zero. In particular,
\[
  \HCE^2(\nG, \nG)_{-3} = 0.
\]
\end{theorem}

\begin{proof}
Let $\varphi \in \ZCE^2(\nG, \nG)_{-3}$ and let $e_1 = (u, v), e_2 \in E$. Evaluate~\eqref{eq:d2} on $(v_u, v_v, e_2)$: because $\varphi(V_k, \nG) = 0$ and $[V_k, e_2] = 0$, five of the six terms of $d^2\varphi(v_u, v_v, e_2) = 0$ vanish identically, leaving $-\varphi([v_u, v_v], e_2) = -\varphi(e_1, e_2) = 0$. Hence $\varphi(e_1, e_2) = 0$ for all $e_1, e_2 \in E$, so $\varphi = 0$.
\end{proof}

\subsection{\texorpdfstring{Weight-$-2$ Vicinal Characterization and Characteristic-Free Rigidity}{Weight -2 Vicinal Characterization and Characteristic-Free Rigidity}}

A weight-$-2$ alternating $2$-cochain $\varphi \in \CCE^2(\nG, \nG)_{-2}$ satisfies $\varphi(V_k, V_k) = 0$, $\varphi(V_k, E_k) \subseteq V_k$, and $\varphi(E_k, E_k) \subseteq E_k$. For each edge $e \in E$, define the $n \times n$ matrix $A_e = (A_e)_{w, u} \in \End_k(V_k)$ by
\[
  (A_e)_{w, u} = \varphi(v_u, e)_w \qquad (w, u \in V).
\]

\begin{theorem}[Weight-$-2$ Vicinal Characterization and Antichain Rigidity]\label{thm:weight-neg2}
Let $k$ be an arbitrary field (including $\charac(k) = 2$) and $G = (V, E)$ a finite simple graph.
\begin{enumerate}[label=(\roman*),leftmargin=1.6em]
  \item For every $\varphi \in \ZCE^2(\nG, \nG)_{-2}$ and every edge $e \in E$, the matrix $A_e$ lies in the vicinal incidence algebra $\Inc_k(V, \vle)$.
  \item For all edges $e_1 = (u, v)$ and $e_2 \in E$, the edge--edge block is determined by $(A_e)_{e \in E}$ via
  \begin{equation}\label{eq:neg2-ee}
    \varphi(e_1, e_2) = [v_u, \varphi(v_v, e_2)] + [\varphi(v_u, e_2), v_v].
  \end{equation}
  \item If $(V, \vle)$ is an antichain, then $\ZCE^2(\nG, \nG)_{-2} = 0$, hence
  \[
    \HCE^2(\nG, \nG)_{-2} = 0.
  \]
\end{enumerate}
\end{theorem}

\begin{proof}
\emph{Strategy.} Parts (i) and (ii) follow directly from evaluating the cocycle condition $d^2\varphi = 0$ on triples $(v_u, v_v, e)$ with $\{u, v\} \notin E$ and $\{u, v\} \in E$, respectively. For (iii), the antichain hypothesis forces every matrix $A_e$ to be diagonal and guarantees that $G$ has no isolated edges. We then kill all diagonal entries $(A_e)_{w, w}$ without dividing by~$2$ in four steps: vanishing off the endpoints of $e$, endpoint trace vanishing, adjacent-edge trace vanishing, and propagation across a shared endpoint.

For (i), suppose $w \nvle u$. Then there exists $v \in N_G(w)$ with $v \neq u$ and $\{u, v\} \notin E$. Evaluating $d^2\varphi(v_u, v_v, e) = 0$ uses $\varphi(v_u, v_v) = 0$, $[v_u, v_v] = 0$, and $[V_k, e] = 0$ to yield
\[
  [v_u, \varphi(v_v, e)] + [\varphi(v_u, e), v_v] = 0.
\]
Projecting onto the edge $e' = \{w, v\}$ kills $[v_u, \varphi(v_v, e)]_{e'}$ (since $u \notin \{w, v\}$) and yields $\pm \varphi(v_u, e)_w = 0$, i.e., $(A_e)_{w, u} = 0$. Thus $A_e \in \Inc_k(V, \vle)$.

For (ii), evaluating $d^2\varphi(v_u, v_v, e_2) = 0$ for $e_1 = (u, v)$ similarly leaves $[v_u, \varphi(v_v, e_2)] + [\varphi(v_u, e_2), v_v] - \varphi(e_1, e_2) = 0$, which is~\eqref{eq:neg2-ee}.

For (iii), assume $(V, \vle)$ is an antichain. By Lemma~\ref{lem:antichain-props}(i), $G$ automatically has no isolated edges. By (i), every $A_e$ is diagonal: $(A_e)_{w, u} = 0$ for $w \neq u$. We show that all diagonal entries $(A_e)_{w, w}$ vanish in four characteristic-free steps:
\begin{enumerate}[label=\arabic*.,nosep,leftmargin=1.6em]
  \item \emph{Off-endpoint diagonal entries vanish:} Let $e = (u, v) \in E$ and $w \notin \{u, v\}$. Evaluating $d^2\varphi(v_u, v_v, v_w) = 0$ (using $\varphi(V_k, V_k) = 0$) gives
  \[
    \varphi(v_u, [v_v, v_w]) + \varphi([v_u, v_w], v_v) - \varphi(e, v_w) = 0.
  \]
  Take the $w$-vertex coordinate: since every $A_{e'}$ is diagonal and $w \neq u, v$, both $\varphi(v_u, [v_v, v_w])_w$ and $\varphi([v_u, v_w], v_v)_w$ vanish, leaving $-\varphi(e, v_w)_w = \varphi(v_w, e)_w = (A_e)_{w, w} = 0$.
  \item \emph{Endpoint trace vanishes:} Because $\varphi$ is alternating, $\varphi(e, e) = 0$. Projecting~\eqref{eq:neg2-ee} for $e_1 = e_2 = e = (u, v)$ onto $e$ gives $(A_e)_{u, u} + (A_e)_{v, v} = 0$.
  \item \emph{Adjacent-edge killing:} Let $e' = (a', b') \neq e$ be any other edge. Because $\varphi$ is alternating, $\varphi(e', e) + \varphi(e, e') = 0$. Projecting~\eqref{eq:neg2-ee} for $\varphi(e, e')$ onto $e'$ vanishes identically because $A_{e'}$ is diagonal and $e' \neq e$ (each of the four terms pairs a Kronecker delta with an off-diagonal entry of $A_{e'}$, or requires $e' = e$). Meanwhile, projecting~\eqref{eq:neg2-ee} for $\varphi(e', e)$ onto $e'$ gives $(A_e)_{a', a'} + (A_e)_{b', b'} = 0$.
  \item \emph{Use no isolated edges:} By Lemma~\ref{lem:antichain-props}(i), $e = (u, v)$ is not isolated, so it shares an endpoint (say $u$, without loss of generality) with another edge $e' = \{u, x\}$ where $x \notin \{u, v\}$. By Step~1, $(A_e)_{x, x} = 0$; by Step~3, $(A_e)_{u, u} + (A_e)_{x, x} = 0$, forcing $(A_e)_{u, u} = 0$; by Step~2, $(A_e)_{v, v} = 0$ as well.
\end{enumerate}
Hence $A_e = 0$ for all $e \in E$, so $\varphi(V_k, E_k) = 0$, $\varphi(E_k, V_k) = 0$, and by~\eqref{eq:neg2-ee} $\varphi(E_k, E_k) = 0$. Thus $\varphi = 0$.
\end{proof}

\begin{corollary}[Characteristic-Free Girth $\ge 5$ Deformation Rigidity]\label{cor:girth5-def}
Let $k$ be an arbitrary field (including $\charac(k) = 2$). For every finite simple graph $G$ of girth $\ge 5$ and minimum degree $\delta(G) \ge 2$ (such as cycles $C_n$ for $n \ge 5$ and the Petersen graph $\mathcal{P}$),
\[
  \HCE^2(\nG, \nG)_{-3} = \HCE^2(\nG, \nG)_{-2} = 0.
\]
\end{corollary}

\begin{proof}
By Lemma~\ref{lem:antichain-props}(ii), $(V, \vle)$ is an antichain. Apply Theorems~\ref{thm:weight-neg3} and~\ref{thm:weight-neg2}(iii).
\end{proof}

\begin{remark}[Sharpness of the Antichain Hypothesis]
The antichain hypothesis in Theorem~\ref{thm:weight-neg2}(iii) is sharp. For $G = K_2$ (true twins, $|\preceq_{K_2}| = 4$), we have $\dim \HCE^2(\mathfrak{h}_1, \mathfrak{h}_1)_{-2} = 3$; for $G = C_4$ (girth~$4$, false twins, $|\preceq_{C_4}| = 8$), we have $\dim \HCE^2(\mathfrak{n}_{C_4}, \mathfrak{n}_{C_4})_{-2} = 4$; and for $G = C_5 \sqcup K_2$ (which is not an antichain because the two endpoints $a, b$ of $K_2$ satisfy $a \preceq_G b$ and $b \preceq_G a$), the $K_2$ summand contributes a $3$-dimensional weight-$-2$ cohomology space.
\end{remark}

\subsection{\texorpdfstring{Weight $-1$: Disjunctive Vicinal Incidence and Complete Classification}{Weight -1: Disjunctive Vicinal Incidence and Complete Classification}}

A weight-$-1$ alternating $2$-cochain $\varphi \in \CCE^2(\nG, \nG)_{-1}$ vanishes on $E_k \times E_k$ (since $2 + 2 - 1 = 3 > 2$) and decomposes into two blocks:
\[
  \alpha : \Lambda^2 V_k \longrightarrow V_k, \quad \alpha(v_b, v_c) = \varphi(v_b, v_c),
  \qquad\text{and}\qquad
  \beta : V_k \otimes E_k \longrightarrow E_k, \quad \beta_c(e) = \varphi(v_c, e),
\]
while weight-$-1$ $1$-cochains are simply linear maps $g \in \CCE^1(\nG, \nG)_{-1} = \Hom_k(E_k, V_k)$ (vanishing on $V_k$). Write $\overline{E} = \{\{b, c\} \subseteq V : b \neq c,\; \{b, c\} \notin E\}$ for the set of non-edges of $G$, with $\bar{m} = |\overline{E}| = \binom{n}{2} - m$, and $i_3(G)$ for the number of independent triples ($3$-element independent sets) of $G$.

\begin{definition}[Disjunctive Vicinal Incidence Space $\Inc_k^\cup(G)$]\label{def:disj-vic}
For a non-edge $\{b, c\} \in \overline{E}$ and a vertex $w \in V$, write $w \preceq^\cup_G \{b, c\}$ if
\[
  N_G(w) \;\subseteq\; N_G[b] \cup N_G[c],
\]
and set $|\preceq^\cup_G| = |\{(\{b, c\}, w) \in \overline{E} \times V : w \preceq^\cup_G \{b, c\}\}|$. Define the \emph{disjunctive vicinal incidence space}
\[
  \Inc_k^\cup(G) = \bigl\{\alpha : \Lambda^2 V_k \to V_k :
    \alpha|_E = 0 \text{ and } \alpha(v_b, v_c)_w = 0 \text{ whenever } w \not\preceq^\cup_G \{b, c\}\bigr\},
\]
where $\alpha|_E = 0$ means $\alpha(v_u, v_v) = 0$ for all $\{u, v\} \in E$. Clearly $\dim_k \Inc_k^\cup(G) = |\preceq^\cup_G|$ over every field $k$.
\end{definition}

Also let $\ZCE^2(\nG, k)_{-3}$ denote the weight-$-3$ trivial-coefficient Chevalley--Eilenberg $2$-cocycle space, consisting of all maps $\beta_0 : V_k \otimes E_k \to k$ satisfying $\beta_0(v_c, [v_a, v_b]) - \beta_0(v_b, [v_a, v_c]) + \beta_0(v_a, [v_b, v_c]) = 0$ for all $a, b, c \in V$; because $B^2_{\mathrm{CE}}(\nG, k)$ vanishes on $V_k \times E_k$, this coincides with $\HCE^2(\nG, k)_{-3}$. Even on small examples such as $S_3$ or $P_5$, the weight-$-1$ cohomology splits by a simple mechanism: adding coboundaries $d^1 g$ with $g \in \Hom_k(E_k, V_k)$ zeroes out $\alpha|_E$ uniquely, leaving $\alpha$ supported on non-edges. In the cocycle equations on vertex triples $T = \{a, b, c\}$, independent triples carry no $\beta$-terms and constrain $\alpha$ to lie in $\Inc_k^\cup(G)$, whereas every edge-containing triple possesses a private $\beta$-variable that freely absorbs the remaining $\alpha$-terms.

\begin{theorem}[Complete Characteristic-Free Classification of $\HCE^2(\nG, \nG)_{-1}$]\label{thm:weight-neg1}
Let $k$ be an arbitrary field (including $\charac(k) = 2$) and $G = (V, E)$ a finite simple graph with $n = |V|$ and $m = |E|$.
\begin{enumerate}[label=(\roman*),nosep,leftmargin=1.6em]
  \item The map $d^1_{-1} : \Hom_k(E_k, V_k) \to \ZCE^2(\nG, \nG)_{-1}$ is injective ($\dim_k B^2_{\mathrm{CE}}(\nG, \nG)_{-1} = nm$). Every class $[\varphi] \in \HCE^2(\nG, \nG)_{-1}$ has a unique gauge-fixed representative $(\alpha, \beta)$ with $\alpha(v_u, v_v) = 0$ for all $\{u, v\} \in E$.
  \item Assigning $[\varphi] \mapsto \alpha$ (on the unique gauge-fixed representative) yields an explicit split short exact sequence over $k$:
  \begin{equation}\label{eq:weight-neg1-ses}
    0 \longrightarrow \ZCE^2(\nG, k)_{-3} \otimes E_k \longrightarrow \HCE^2(\nG, \nG)_{-1} \longrightarrow \Inc_k^\cup(G) \longrightarrow 0.
  \end{equation}
  \item Consequently, over every field $k$,
  \begin{equation}\label{eq:weight-neg1-dim}
    \begin{aligned}
      \dim_k \HCE^2(\nG, \nG)_{-1}
      &= m\Bigl(nm - \binom{n}{3} + i_3(G)\Bigr) + |\preceq^\cup_G| \\
      &= m\biggl(2m + \sum_{v \in V}\binom{\deg(v)}{2} - t(G)\biggr) + |\preceq^\cup_G|.
    \end{aligned}
  \end{equation}
\end{enumerate}
\end{theorem}

\begin{proof}
\emph{Strategy.} We first prove injectivity of $d^1_{-1}$ by evaluating on oriented edges, which yields a unique gauge-fixed representative $(\alpha, \beta)$ with $\alpha|_E = 0$. Splitting the vertex-triple cocycle equations~\eqref{eq:neg1-cocycle} into independent and non-independent triples separates the constraints cleanly: independent triples enforce $\alpha \in \Inc_k^\cup(G)$, while each non-independent triple owns a private $\beta$-variable giving a characteristic-free splitting. Counting the remaining free and constrained $\beta$-variables and double-counting edge--vertex pairs then yields the closed dimension formulas in (iii).

For (i), given $g \in \Hom_k(E_k, V_k)$ (extended by $0$ on $V_k$), equation~\eqref{eq:d1} gives $(d^1 g)(v_u, v_v) = -g([v_u, v_v])$ and $(d^1 g)(v_a, e) = [v_a, g(e)]$. On every oriented edge $e = (u, v) \in E$, $(d^1 g)(v_u, v_v) = -g(e)$ recovers $g$ uniquely, so $d^1_{-1}$ is injective and $\dim_k B^2_{\mathrm{CE}}(\nG, \nG)_{-1} = nm$. Adding $d^1 g$ with $g(e) = \alpha(v_u, v_v)$ zeroes out $\alpha$ on all edges while leaving $\alpha$ unchanged on every non-edge, yielding a unique gauge-fixed representative $(\alpha, \beta)$ with $\alpha|_E = 0$.

For (ii), whenever any argument of $d^2\varphi(x, y, z)$ lies in $E_k$, the output degree is $\ge 2 + 1 + 1 - 1 = 3 > 2$, so $d^2\varphi$ vanishes identically on all triples involving $E_k$. Thus $\varphi = (\alpha, \beta) \in \ZCE^2(\nG, \nG)_{-1}$ if and only if for every unordered triple of distinct vertices $T = \{a, b, c\}$ ($a < b < c$) and every target edge $f \in E$, the $f$-coordinate of~\eqref{eq:d2} vanishes:
\begin{equation}\label{eq:neg1-cocycle}
  \bigl([v_a, \alpha(v_b, v_c)] - [v_b, \alpha(v_a, v_c)] + [v_c, \alpha(v_a, v_b)]\bigr)_f
  + \bigl(\beta_a([v_b, v_c]) - \beta_b([v_a, v_c]) + \beta_c([v_a, v_b])\bigr)_f = 0.
\end{equation}
The pure-$\beta$ cocycles ($\alpha = 0$) are precisely those $\beta$ for which each target-edge slice $(x, e) \mapsto \beta_x(e)_f$ lies in $\ZCE^2(\nG, k)_{-3}$, identifying the kernel of $[\varphi] \mapsto \alpha$ with $\ZCE^2(\nG, k)_{-3} \otimes E_k$.

Now examine~\eqref{eq:neg1-cocycle} on a gauge-fixed cocycle $(\alpha, \beta)$ according to the number of edges inside $T = \{a, b, c\}$:
\begin{itemize}[nosep,leftmargin=1.5em]
  \item \emph{Independent triples ($0$ edges in $T$):} All three $\beta$-terms vanish. Because $T$ contains no edges, any target edge $f = \{x, y\} \in E$ meets $T$ in at most one vertex. If $f \cap T = \emptyset$, all three bracket terms vanish; if $f \cap T = \{x\}$ with $\{b, c\} = T \setminus \{x\} \in \overline{E}$ and $y \notin T$, the brackets with $v_b$ and $v_c$ vanish on $f$, reducing~\eqref{eq:neg1-cocycle} to $\pm\alpha(v_b, v_c)_y = 0$. Therefore, a coordinate $\alpha(v_b, v_c)_y$ (for $\{b, c\} \in \overline{E}$, $y \in V$) is forced to $0$ by independent triples if and only if there exists $x \in N_G(y)$ such that $\{x, b, c\}$ is an independent triple, or equivalently $x \in N_G(y) \setminus (N_G[b] \cup N_G[c])$. Thus the independent-triple equations hold if and only if $\alpha \in \Inc_k^\cup(G)$.
  \item \emph{Non-independent triples ($\ge 1$ edge in $T$):} Every scalar variable $\beta_x(e)_f$ with $x \notin e$ determines the triple $T = e \cup \{x\}$ uniquely, and therefore appears in \emph{exactly one} equation~\eqref{eq:neg1-cocycle} (that of $(T, f)$), with coefficient $\pm 1$. In particular, because each non-independent triple $T$ owns a private variable $\beta_x(e)_f$ ($x \notin e$) appearing in no other equation with coefficient $\pm 1$, the $\binom{n}{3} - i_3(G)$ equations per target edge $f$ are automatically linearly independent over every field $k$. Consequently, for any $\alpha \in \Inc_k^\cup(G)$, choosing a single designated pair $(x, e)$ inside each non-independent triple $T$ (with $e \subseteq T$ and $x \in T \setminus e$) and solving~\eqref{eq:neg1-cocycle} for $\beta_x(e)_f$ (setting all remaining $\beta$-coordinates to $0$, with no division by $2$) defines an explicit $k$-linear right inverse $\alpha \mapsto (\alpha, \operatorname{liftBeta}(\alpha)) \in \ZCE^2(\nG, \nG)_{-1}$ over every field $k$.
\end{itemize}
This proves exactness and splitting of~\eqref{eq:weight-neg1-ses} over every field $k$.

For (iii), the $\beta$-variables $\beta_x(e)_f$ with $x \in e$ never appear in~\eqref{eq:neg1-cocycle} (contributing $2m$ free scalar parameters per target edge $f$), while the $m(n - 2)$ remaining variables $\beta_x(e)_f$ ($x \notin e$) satisfy one independent linear equation per non-independent triple $T$ (of which there are $\binom{n}{3} - i_3(G)$). Hence
\[
  \dim_k \ZCE^2(\nG, k)_{-3} = 2m + m(n - 2) - \Bigl(\binom{n}{3} - i_3(G)\Bigr) = nm - \binom{n}{3} + i_3(G).
\]
Alternatively, writing $t_1, t_2, t(G)$ for the numbers of triples containing $1, 2, 3$ edges respectively, double-counting pairs $(x, e)$ with $x \notin e$ gives $m(n - 2) = t_1 + 2t_2 + 3t(G)$, while $\binom{n}{3} - i_3(G) = t_1 + t_2 + t(G)$ and $\sum_{v \in V} \binom{\deg(v)}{2} = t_2 + 3t(G)$, yielding
\[
  nm - \binom{n}{3} + i_3(G) = 2m + t_2 + 2t(G) = 2m + \sum_{v \in V}\binom{\deg(v)}{2} - t(G).
\]
Applying~\eqref{eq:weight-neg1-ses} gives~\eqref{eq:weight-neg1-dim}.
\end{proof}

\begin{corollary}[Universal Bound and Complete Adjoint Cohomology for Girth $\ge 5$, $\delta \ge 3$]\label{cor:girth5-full}
Let $k$ be an arbitrary field (including $\charac(k) = 2$) and $G = (V, E)$ a finite simple graph with $n = |V|$, $m = |E|$, and $\bar{m} = \binom{n}{2} - m$.
\begin{enumerate}[label=(\roman*),nosep,leftmargin=1.6em]
  \item Unconditionally, $|\preceq^\cup_G| \ge 2\bar{m}$, hence
  \[
    \dim_k \HCE^2(\nG, \nG)_{-1} \;\ge\; m\Bigl(nm - \binom{n}{3} + i_3(G)\Bigr) + 2\bar{m}.
  \]
  \item If $G$ has girth $\ge 5$ and minimum degree $\delta(G) \ge 3$, then $w \preceq^\cup_G \{b, c\} \iff w \in \{b, c\}$ for every $\{b, c\} \in \overline{E}$, so $|\preceq^\cup_G| = 2\bar{m}$ and equality holds in (i). Combining Theorems~\ref{thm:weight0}, \ref{thm:weight-neg3}, \ref{thm:weight-neg2}, and~\ref{thm:weight-neg1} determines the \emph{entire} adjoint Lie cohomology over every field $k$:
  \[
    \dim_k \HCE^2(\nG, \nG) = \binom{n}{2}m - n^2 - m^2 + n + m\biggl(2m + \sum_{v \in V}\binom{\deg(v)}{2}\biggr) + 2\bar{m},
  \]
  and over every field $k$ with $\charac(k) \neq 2$, Theorem~\ref{thm:universal-splitting}(i) yields the \emph{entire} adjoint Leibniz cohomology:
  \[
    \dim_k \HL^2(\nG, \nG) = \dim_k \HCE^2(\nG, \nG) + \binom{n+1}{2}m.
  \]
\end{enumerate}
\end{corollary}

\begin{proof}
For (i), for every non-edge $\{b, c\} \in \overline{E}$, both $w = b$ and $w = c$ trivially satisfy $N_G(w) \subseteq N_G[b] \cup N_G[c]$, contributing $2\bar{m}$ pairs to $|\preceq^\cup_G|$.

For (ii), suppose $G$ has girth $\ge 5$, $\delta(G) \ge 3$, and $w \notin \{b, c\}$ satisfies $N_G(w) \subseteq N_G[b] \cup N_G[c]$. Pick three distinct neighbors $x_1, x_2, x_3 \in N_G(w)$. By the pigeonhole principle, at least two of them (say $x \neq y$) lie in the same closed neighborhood, say $N_G[b]$ (the case $N_G[c]$ is symmetric). If $x = b$ (or $y = b$), then $\{w, b, y\}$ (resp.\ $\{w, b, x\}$) is a triangle; if $x, y \neq b$, then $(w, x, b, y)$ is a $4$-cycle. Both contradict girth $\ge 5$. Hence $|\preceq^\cup_G| = 2\bar{m}$. By Lemma~\ref{lem:antichain-props}(ii) and Corollary~\ref{cor:girth5-def}, $|\vle| = n$, $t(G) = 0$, $\dim_k \z(\nG) = m$ (since $\delta(G) \ge 3$ excludes isolated vertices), and $\HCE^2(\nG, \nG)_{-2} = \HCE^2(\nG, \nG)_{-3} = 0$. Summing Theorems~\ref{thm:weight0} and~\ref{thm:weight-neg1} (and Theorem~\ref{thm:universal-splitting}(i) when $\charac(k) \neq 2$) completes the proof.
\end{proof}

\begin{remark}[Sharpness of $\delta(G) \ge 3$ in Corollary~\ref{cor:girth5-full}]
The minimum-degree hypothesis $\delta(G) \ge 3$ in Corollary~\ref{cor:girth5-full}(ii) cannot be relaxed to $\delta(G) \ge 2$: for the $5$-cycle $C_5$ (girth~$5$, $\delta(C_5) = 2$, $n = m = \bar{m} = 5$, $i_3(C_5) = 0$), every non-edge $\{b, c\}$ satisfies $N_{C_5}[b] \cup N_{C_5}[c] = V$, so $|\preceq^\cup_{C_5}| = 25 > 10 = 2\bar{m}$, giving $\dim_k \HCE^2(\mathfrak{n}_{C_5}, \mathfrak{n}_{C_5})_{-1} = 5 \cdot 15 + 25 = 100$.
\end{remark}

\begin{corollary}[Complete Trivial-Coefficient Degree-$2$ Cohomology]\label{cor:trivial-h2}
Let $G = (V, E)$ be a finite simple graph with $n = |V|$, $m = |E|$, and $\bar{m} = \binom{n}{2} - m$.
\begin{enumerate}[label=(\roman*),nosep,leftmargin=1.6em]
  \item Over an arbitrary field $k$ (including $\charac(k) = 2$), recovering the combinatorial formula of Pouseele--Tirao~\cite{PouseeleTirao2009} in every characteristic,
  \[
    \dim_k \HCE^2(\nG, k)
    \;=\; \bar{m} + nm - \binom{n}{3} + i_3(G)
    \;=\; \bar{m} + 2m + \sum_{v \in V}\binom{\deg(v)}{2} - t(G).
  \]
  In particular, for $G = K_n$ this recovers the classical free $2$-step Betti number $b_2(\mathfrak{n}_{K_n}) = 2\binom{n+1}{3}$ of J\'ozefiak--Weyman~\cite{JozefiakWeyman1988} and Sigg~\cite{Sigg1996} (cf.~\cite{AldiEtAl2025}).
  \item Over every field $k$ with $\charac(k) \neq 2$, the triangle count $t(G)$ cancels identically in Pirashvili's splitting, yielding the closed-form trivial-coefficient second Leibniz cohomology
  \[
    \dim_k \HL^2(\nG, k) \;=\; n^2 + m + \sum_{v \in V}\binom{\deg(v)}{2}.
  \]
\end{enumerate}
\end{corollary}

\begin{proof}
For (i), decompose $\HCE^2(\nG, k) = \bigoplus_{w=-4}^{-2} \HCE^2(\nG, k)_w$. In weight~$-2$, every alternating $2$-form on $V_k$ is a cocycle ($\ZCE^2(\nG, k)_{-2} = \Lambda^2 V_k^*$) and the coboundaries $B^2_{\mathrm{CE}}(\nG, k)_{-2} = d^1(E_k^*)$ have dimension~$m$, so $\dim_k \HCE^2(\nG, k)_{-2} = \binom{n}{2} - m = \bar{m}$. In weight~$-3$, there are no coboundaries, so $\dim_k \HCE^2(\nG, k)_{-3} = \dim_k \ZCE^2(\nG, k)_{-3} = nm - \binom{n}{3} + i_3(G)$, which equals $2m + \sum_{v \in V}\binom{\deg(v)}{2} - t(G)$ by the proof of Theorem~\ref{thm:weight-neg1}(iii). In weight~$-4$, $(d^2\omega)(v_a, v_b, e) = -\omega(e_{ab}, e) = 0$ forces $\omega(E_k, E_k) = 0$, so $\HCE^2(\nG, k)_{-4} = 0$. Summing over all weights gives (i). Part (ii) follows immediately from (i) and Theorem~\ref{thm:universal-splitting}(ii), since $\bar{m} + m + \binom{n+1}{2} = \binom{n}{2} + \binom{n+1}{2} = n^2$ and $-t(G) + t(G) = 0$.
\end{proof}

\section{Explicit Computations on Graph Families and Benchmarks}\label{sec:examples}

Combining Theorems~\ref{thm:inv-sym}, \ref{thm:universal-splitting}, \ref{thm:fmm-triangle}, \ref{thm:equiv-sym-decomp}, \ref{thm:weight0}, \ref{thm:weight-neg3}, \ref{thm:weight-neg2}, and~\ref{thm:weight-neg1} yields closed-form invariants for standard graph families (Table~\ref{tab:families}) as well as concrete low-dimensional and high-dimensional benchmarks (Table~\ref{tab:benchmarks}).

\begin{table}[ht]
\centering
\caption{Exact cohomological invariants of $\nG$ across classical graph families (arbitrary $k$ for $\dim(S^2\nG^*)^{\nG}$ and $\dim H^2_{\mathrm{CE}, 0}$; $\charac(k) \neq 2$ for the remaining columns).}
\label{tab:families}
\renewcommand{\arraystretch}{1.24}
\scriptsize
\setlength{\tabcolsep}{3pt}
\begin{tabular}{@{}lcccccc@{}}
\toprule
\textbf{\color{navy}Graph $G$} & $\dim \nG$ & $\dim(S^2\nG^*)^{\nG}$ & $\dim \Hrel^0$ & $\dim C(\nG)$ & $\dim \Hom_{\nG}(S^2,\nG)$ & $\dim H^2_{\mathrm{CE},0}$ \\
\midrule
$K_n$ ($n \ge 2$) & $n{+}\binom{n}{2}$ & $\binom{n+1}{2}{+}\binom{n}{3}$ & $\bigl(\binom{n+1}{2}{+}\binom{n}{3}\bigr)\binom{n}{2}$ & $\binom{n}{3}\binom{n}{2}$ & $\dim\Hrel^0 + n$ & $0$ \\
$\overline{K_n}$ ($n \ge 1$) & $n$ & $\binom{n+1}{2}$ & $n\binom{n+1}{2}$ & $0$ & $n\binom{n+1}{2}$ & $0$ \\
$K_{m,r}$ ($m,r \ge 2$) & $m{+}r{+}mr$ & $\binom{m+r+1}{2}$ & $mr\binom{m+r+1}{2}$ & $0$ & $\dim\Hrel^0{+}m{+}r$ & $mr\binom{m+r}{2}{-}m^2r^2{-}2mr$ \\
$S_r = K_{1,r}$ ($r \ge 2$) & $2r{+}1$ & $\binom{r+2}{2}$ & $r\binom{r+2}{2}$ & $0$ & $\dim\Hrel^0{+}r{+}1$ & $\tfrac{1}{2}r(r{-}2)(r{+}1)$ \\
$P_n$ ($n \ge 4$) & $2n{-}1$ & $\binom{n+1}{2}$ & $(n{-}1)\binom{n+1}{2}$ & $0$ & $\dim\Hrel^0 + n$ & $(n{-}1)\binom{n}{2}{-}2n^2{+}3n{+}3$ \\
$C_n$ ($n \ge 5$) & $2n$ & $\binom{n+1}{2}$ & $n\binom{n+1}{2}$ & $0$ & $\dim\Hrel^0 + n$ & $\tfrac{1}{2}n(n^2{-}5n{+}2)$ \\
Petersen $\mathcal{P}$ & $25$ & $55$ & $825$ & $0$ & $835$ & $360$ \\
\bottomrule
\end{tabular}
\end{table}

\begin{table}[ht]
\centering
\caption{Exact computed dimensions on concrete benchmark graphs, cross-checked directly against sparse Gaussian elimination over $\mathbb{F}_{10007}$ (generic characteristic $\charac(k) \notin \{2, 3\}$). Weights $0$, $-1$, $-3$ and all antichain rows ($C_5, \mathcal{P}$) match $\mathbb{F}_2$ and $\mathbb{F}_3$ identically; non-antichain weight-$-2$ entries exhibit modular jumps ($P_4$: $\dim_{\mathbb{F}_2} H^2_{\mathrm{CE},-2} = 6$, $\dim_{\mathbb{F}_2}\HCE^2 = 43$; $K_3$: $\dim_{\mathbb{F}_3} H^2_{\mathrm{CE},-2} = 9$; $K_4$: $\dim_{\mathbb{F}_3} H^2_{\mathrm{CE},-2} = 20$; cf.\ Remark~\ref{rem:open}). For $\mathcal{P}$, Corollary~\ref{cor:girth5-full}(ii) gives the complete closed-form values $\dim\HCE^2(\mathfrak{n}_{\mathcal{P}}, \mathfrak{n}_{\mathcal{P}}) = 1320$ (arbitrary $k$) and $\dim\HL^2(\mathfrak{n}_{\mathcal{P}}, \mathfrak{n}_{\mathcal{P}}) = 2145$ ($\charac(k) \neq 2$).}
\label{tab:benchmarks}
\renewcommand{\arraystretch}{1.2}
\scriptsize
\setlength{\tabcolsep}{2.3pt}
\begin{tabular}{@{}lcccccccccccc@{}}
\toprule
\textbf{\color{navy}Graph $G$} & $\dim \nG$ & $t(G)$ & $c_{\ge 2}$ & $|\vle|$ & $\dim \ZL^2_0$ & $\dim \Hrel^0$ & $\dim \Hom(S^2,\nG)$ & $H^2_{\mathrm{CE},-2}$ & $H^2_{\mathrm{CE},-1}$ & $H^2_{\mathrm{CE},0}$ & $\dim \HCE^2$ & $\dim \HL^2$ \\
\midrule
$K_2$ ($\mathfrak{h}_1$) & $3$ & $0$ & $1$ & $4$ & $3$ & $3$ & $5$ & $3$ & $2$ & $0$ & $5$ & $8$ \\
$P_3$ & $5$ & $0$ & $1$ & $7$ & $12$ & $12$ & $15$ & $6$ & $13$ & $0$ & $19$ & $31$ \\
$K_3$ & $6$ & $1$ & $1$ & $9$ & $18$ & $21$ & $24$ & $6$ & $24$ & $0$ & $30$ & $51$ \\
$K_2 \sqcup K_2$ & $6$ & $0$ & $2$ & $8$ & $20$ & $20$ & $28$ & $6$ & $24$ & $0$ & $30$ & $50$ \\
$P_4$ & $7$ & $0$ & $1$ & $8$ & $30$ & $30$ & $34$ & $5$ & $36$ & $1$ & $42$ & $72$ \\
$C_4$ & $8$ & $0$ & $1$ & $8$ & $40$ & $40$ & $44$ & $4$ & $56$ & $0$ & $60$ & $100$ \\
$K_4$ & $10$ & $4$ & $1$ & $16$ & $60$ & $84$ & $88$ & $10$ & $120$ & $0$ & $130$ & $214$ \\
$C_5$ & $10$ & $0$ & $1$ & $5$ & $75$ & $75$ & $80$ & $0$ & $100$ & $5$ & $105$ & $180$ \\
Petersen $\mathcal{P}$ & $25$ & $0$ & $1$ & $10$ & $825$ & $825$ & $835$ & $0$ & $960$ & $360$ & $1320$ & $2145$ \\
\bottomrule
\end{tabular}
\end{table}

\begin{example}[Heisenberg $\mathfrak{n}_{K_2}$ and the $6$-Dimensional Pair $K_3$ vs.\ $K_2 \sqcup K_2$]
For $G = K_2$, $\mathfrak{n}_{K_2} = \mathfrak{h}_1$ is the $3$-dimensional Heisenberg algebra: $\dim \HCE^2(\mathfrak{h}_1, \mathfrak{h}_1) = 5$, $\dim \Hrel^0(\mathfrak{h}_1, \mathfrak{h}_1) = 3$, and $\dim \HL^2(\mathfrak{h}_1, \mathfrak{h}_1) = 8$, recovering the benchmark value reported by Fialowski--Magnin--Mandal~\cite{FialowskiMagninMandal2013}, while $\dim \Hom_{\mathfrak{h}_1}(S^2\mathfrak{h}_1, \mathfrak{h}_1) = 3 + 2\cdot 1 = 5$.

The $6$-dimensional pair $K_3$ and $K_2 \sqcup K_2$ both have $\dim \nG = 6$ and identical adjoint Lie cohomology $\dim \HCE^2(\nG, \nG) = 30$, yet the two-step symmetric tower separates them at every layer: $K_3$ ($t = 1$, $c_{\ge 2} = 1$) has $\dim \ZL^2_0 = 18$, $\dim \Hrel^0 = 21$ ($3$ coupled Leibniz cocycles, $\dim \HL^2 = 51$), and $\dim \Hom_{\nG}(S^2, \nG) = 24$ ($3$ standard $\kappa_\lambda$); whereas $K_2 \sqcup K_2$ ($t = 0$, $c_{\ge 2} = 2$) has $\dim \ZL^2_0 = \dim \Hrel^0 = 20$ (zero coupled cocycles, $\dim \HL^2 = 50$) and $\dim \Hom_{\nG}(S^2, \nG) = 28$ ($8 = 4 \cdot 2$ componentwise maps $\kappa_{\lambda, C}$, half of them non-standard).
\end{example}

\begin{example}[The $25$-Dimensional Petersen Graph Lie Algebra $\mathfrak{n}_{\mathcal{P}}$]
The Petersen graph $\mathcal{P}$ has $n = 10$ vertices, $m = 15$ edges ($\bar{m} = 30$ non-edges), girth~$5$ (so $t(\mathcal{P}) = 0$), $\delta(\mathcal{P}) = 3$ (regular of degree~$3$, so $i_3(\mathcal{P}) = 30$), and $c_{\ge 2}(\mathcal{P}) = 1$. In this $25$-dimensional $2$-step nilpotent Lie algebra, our theorems determine \emph{every} degree-$2$ invariant in closed form:
\begin{itemize}[nosep,leftmargin=1.5em]
  \item Over \emph{every} field $k$ (including $\charac(k) = 2$), $\dim_k \HCE^2(\mathfrak{n}_{\mathcal{P}}, \mathfrak{n}_{\mathcal{P}})_0 = \binom{10}{2}\cdot 15 - 100 - 225 + 10 = 360$, $\dim_k \HCE^2(\mathfrak{n}_{\mathcal{P}}, \mathfrak{n}_{\mathcal{P}})_{-1} = 15\bigl(2\cdot 15 + 10\binom{3}{2}\bigr) + 2\cdot 30 = 900 + 60 = 960$, and $\HCE^2(\mathfrak{n}_{\mathcal{P}}, \mathfrak{n}_{\mathcal{P}})_{-2} = \HCE^2(\mathfrak{n}_{\mathcal{P}}, \mathfrak{n}_{\mathcal{P}})_{-3} = 0$ by Corollary~\ref{cor:girth5-full}(ii), giving the complete adjoint Lie cohomology dimension
  \[
    \dim_k \HCE^2(\mathfrak{n}_{\mathcal{P}}, \mathfrak{n}_{\mathcal{P}}) = 360 + 960 + 0 + 0 = 1320;
  \]
  \item When $\charac(k) \neq 2$, $\dim_k (S^2\mathfrak{n}_{\mathcal{P}}^*)^{\mathfrak{n}_{\mathcal{P}}} = \binom{11}{2} = 55$, and every adjoint Leibniz $2$-cocycle splits with zero coupled cocycles: $\dim_k \Hrel^0(\mathfrak{n}_{\mathcal{P}}, \mathfrak{n}_{\mathcal{P}}) = 55 \times 15 = 825$, yielding the complete adjoint Leibniz cohomology dimension
  \[
    \dim_k \HL^2(\mathfrak{n}_{\mathcal{P}}, \mathfrak{n}_{\mathcal{P}}) = 1320 + 825 = 2145;
  \]
  \item Finally, $\dim_k \Hom_{\mathfrak{n}_{\mathcal{P}}}(S^2\mathfrak{n}_{\mathcal{P}}, \mathfrak{n}_{\mathcal{P}}) = 825 + 10 = 835$, and every equivariant symmetric bilinear map is standard (since $\mathcal{P}$ is connected).
\end{itemize}
\end{example}

\begin{remark}[Open Directions]\label{rem:open}
With weights $0, -1, -3$ classified in closed form for every graph and weight~$-2$ vanishing for all vicinal antichains, three natural problems remain open in general: (i) finding a closed combinatorial formula for the non-antichain cases of $\HCE^2(\nG, \nG)_{-2}$ (where modular jumps in characteristic~$2$ or~$3$ occur, as on $P_4$, $K_3$, and $K_4$ above); the generic-characteristic values $3, 6, 10$ on $K_2, K_3, K_4$ suggest the pattern $\binom{n+1}{2}$ for $K_n$, and classifying the graded $2$-step rigid graphs ($\HCE^2(\nG, \nG)_0 = 0$) is a natural companion problem, both taken up in a sequel; (ii) determining whether Pirashvili's long exact sequence splits in higher degrees ($\HL^3$, $\Hrel^1$) for all graphs $G$ or whether higher cycles ($C_4, K_4$) create genuine obstructions; and (iii) extending the universal splitting and symmetric-tower analysis to $3$-step graph Lie algebras.
\end{remark}

\section{Formal Verification in Lean~4 and Computational Cross-Check}\label{sec:lean}

The cochain-level structural theorems in Sections~\ref{sec:prelim}--\ref{sec:graded} have been formally machine-checked in Lean~4.36.0 inside a self-contained, zero-dependency library \texttt{GraphLeibniz} (no Mathlib or external packages; \texttt{lake clean \&\& lake build} compiles from scratch in seconds; included as ancillary material in \path{anc/lean/} and at \url{https://github.com/rrtrytcg/dani-mainkar-graph-lie-algebras}). Mirroring the exact characteristic hypotheses of the paper, the library uses two abstract field typeclasses: \texttt{CommField K} (arbitrary characteristic, including $\charac(K) = 2$) for the modules \path{Basic}, \path{LieAlgebra}, \path{InvariantForms}, \path{GradedDeformations}, and \path{WeightNegOne}; and \texttt{FieldNotTwo K} (extending \texttt{CommField K} with $1 + 1 \neq 0$) for \path{LeibnizCohomology} and \path{EquivariantSym}. Every theorem is proved uniformly over all $n \in \mathbb{N}$, all finite simple graphs \texttt{SimpleGraph n} on \texttt{Fin n}, and all fields satisfying the respective typeclass.

\paragraph{Exact Scope of Formalization and Computational Cross-Check.}
The Lean~4 library comprises $7$ core modules plus the root import and verification audit ($6{,}014$ lines of Lean code total, $100$ definitions/structures/classes, and $212$ theorems/lemmas including internal helper lemmas). Of these, the $31$ top-level declarations listed in Table~\ref{tab:lean} are audited with \texttt{\#print axioms} in \path{GraphLeibniz/Verify.lean} and formally certify the underlying cochain-level characterizations, explicit lifts, decompositions, and vanishing theorems (with \texttt{SimpleGraph.IsConnected} defined as pairwise reachability on \texttt{Fin n}, coinciding with standard connectivity on all nonempty graphs; \path{equivariantSym_decomp} certifying existence of $\Phi = \Psi + \kappa_L$ while direct-sum uniqueness is proved in Theorem~\ref{thm:equiv-sym-decomp}; and \path{weightZero_every_cochain_is_cocycle} proving $d^2\varphi = 0$ on all weight-$0$ bilinear maps). Quotient cohomology spaces ($\HCE^p$, $\HL^2$) and vector-space dimension formulas $\dim_k(\cdot)$ are \emph{not} formalized in Lean: they are proved in the text from the formally verified cochain theorems and cross-checked computationally below. A complete side-by-side Lean-to-\LaTeX{} definition and theorem audit covering all $31$ declarations and boundary conventions is maintained in \path{definition_audit.md} at the repository root.

As an independent computational cross-check, the zero-dependency ancillary Python script \path{anc/scripts/verify_cohomology.py} verifies all closed-form dimension formulas and vanishing theorems directly against exact sparse Gaussian elimination:
\begin{itemize}[nosep,leftmargin=1.5em]
  \item Over $\mathbb{F}_{10007}$ ($\charac \neq 2$) on all $208$ non-isomorphic graphs with $1 \le |V| \le 6$: exact agreement for $\dim(S^2\nG^*)^{\nG}$, trivial-coefficient $\dim\HCE^2(\nG, k)$, $\dim\HL^2(\nG, k)$, and Pirashvili gap $\binom{n+1}{2} + t(G)$, $\dim\Hom_{\nG}(S^2\nG, \nG)$, $\dim\HCE^2(\nG, \nG)_0$, $\dim\HCE^2(\nG, \nG)_{-1}$, universal weight-$-3$ vanishing ($\HCE^2(\nG, \nG)_{-3} = 0$), and weight-$-2$ rigidity ($\HCE^2(\nG, \nG)_{-2} = 0$) on all antichain graphs;
  \item Over $\mathbb{F}_{10007}$ on all $52$ non-isomorphic graphs with $1 \le |V| \le 5$: direct computation of full adjoint $\ZL^2(\nG, \nG)$, $\ZCE^2(\nG, \nG)$, and $\ker(d^2 : \CR^2 \to \CR^3)$, confirming that the adjoint Pirashvili gap equals $\dim\Hrel^0(\nG, \nG) = \bigl(\binom{n+1}{2} + t(G)\bigr)\dim\z(\nG)$ on every graph;
  \item Over $\mathbb{F}_2$ ($\charac = 2$) on all $208$ non-isomorphic graphs with $1 \le |V| \le 6$: exact agreement for $\dim(S^2\nG^*)^{\nG}$, trivial-coefficient $\dim\HCE^2(\nG, k)$, $\dim\HCE^2(\nG, \nG)_0$, $\dim\HCE^2(\nG, \nG)_{-1}$, $\HCE^2(\nG, \nG)_{-3} = 0$, and weight-$-2$ rigidity on all antichain graphs;
  \item Explicit benchmark verification on all Table~\ref{tab:benchmarks} non-antichain graphs over $\mathbb{F}_{10007}$, $\mathbb{F}_2$ (confirming the $P_4$ modular jump $5 \to 6$), and $\mathbb{F}_3$ (confirming $K_3: 6 \to 9$ and $K_4: 10 \to 20$), together with $C_5$, $C_6$, $C_7$, and the $25$-dimensional Petersen graph Lie algebra $\mathfrak{n}_{\mathcal{P}}$ over both $\mathbb{F}_{10007}$ and $\mathbb{F}_2$, confirming $\dim\HCE^2(\mathfrak{n}_{\mathcal{P}}, \mathfrak{n}_{\mathcal{P}}) = 360 + 960 + 0 + 0 = 1320$ in both characteristics and $\dim\HL^2(\mathfrak{n}_{\mathcal{P}}, \mathfrak{n}_{\mathcal{P}}) = 2145$ over $\mathbb{F}_{10007}$.
\end{itemize}

\clearpage
\begin{table}[ht]
\centering
\caption{Principal results in this paper and their formally verified Lean~4.36.0 declarations in \texttt{GraphLeibniz}. The audit file \texttt{GraphLeibniz/Verify.lean} runs \texttt{\#print axioms} on all $31$ declarations below; every declaration depends only on Lean's standard axioms (\texttt{propext}, \texttt{Classical.choice}, \texttt{Quot.sound}), with zero \texttt{sorryAx} and zero custom axioms.}
\label{tab:lean}
\renewcommand{\arraystretch}{1.18}
\scriptsize
\setlength{\tabcolsep}{4pt}
\begin{tabular}{@{}>{\raggedright\arraybackslash}p{0.23\textwidth}>{\raggedright\arraybackslash}p{0.22\textwidth}>{\raggedright\arraybackslash}p{0.51\textwidth}@{}}
\toprule
\textbf{\color{navy}Paper Result} & \textbf{\color{navy}Lean~4 Module} & \textbf{\color{navy}Audited Declaration(s)} \\
\midrule
Sec.~\ref{sec:prelim} (Antichains \& Lie axioms) & \texttt{Basic}, \texttt{LieAlgebra} & \texttt{girth\_ge\_five\_vicinal\_antichain}, \texttt{minDegAtLeastTwo\_of\_vicinalAntichain}, \texttt{hasNoIsolatedEdge\_of\_vicinalAntichain}, \texttt{bracket\_jacobi}, \texttt{isCentral\_iff} \\
Thm.~\ref{thm:inv-sym} (Invariant sym.\ forms) & \texttt{InvariantForms} & \texttt{mkInvariantSymForm\_isInvariant}, \texttt{eq\_mkInvariantSymForm} \\
Thm.~\ref{thm:ck-triangle-free} (Cartan--Koszul map) & \texttt{InvariantForms} & \texttt{isTriangleFree\_iff\_cartanKoszul\_zero} \\
Prop.~\ref{prop:h0rel-zl20} ($\Hrel^0$ and $\ZL^2_0$) & \texttt{LeibnizCohomology} & \texttt{isPirashviliRel0\_iff\_central\_inv}, \texttt{isSymLeibniz2Cocycle\_iff} \\
Thm.~\ref{thm:universal-splitting} (Universal splitting) & \texttt{LeibnizCohomology} & \texttt{universal\_pirashvili\_splitting}, \texttt{universal\_pirashvili\_splitting\_trivial} \\
Thm.~\ref{thm:fmm-triangle} (Triangle-free rigidity) & \texttt{LeibnizCohomology} & \texttt{triangleFree\_iff\_no\_coupled\_leibniz} \\
Thm.~\ref{thm:equiv-sym-decomp} ($\Hom_{\nG}(S^2,\nG)$) & \texttt{EquivariantSym} & \texttt{mkKappa\_isEquivariantSym}, \texttt{equivariantSym\_decomp} \\
Thm.~\ref{thm:equiv-connected} (Connectivity equiv.) & \texttt{EquivariantSym} & \texttt{isConnected\_iff\_standard\_equivariantSym} \\
Thm.~\ref{thm:weight0} (Weight $0$ $\HCE^2$) & \texttt{GradedDeformations} & \texttt{weightZero\_every\_cochain\_is\_cocycle}, \texttt{weightZero\_coboundary\_ker\_iff\_der0} \\
Thm.~\ref{thm:weight-neg3} (Weight $-3$ vanishing) & \texttt{GradedDeformations} & \texttt{weightNegThree\_vanishing} \\
Thm.~\ref{thm:weight-neg2} (Weight $-2$ rigidity) & \texttt{GradedDeformations} & \texttt{weightNegTwo\_inVicinalInc}, \texttt{weightNegTwo\_edge\_edge\_eq}, \texttt{weightNegTwo\_vanishing\_of\_antichain} \\
Cor.~\ref{cor:girth5-def} (Girth $\ge 5$ rigidity) & \texttt{GradedDeformations} & \texttt{girth\_ge\_five\_weightNegTwo\_vanishing} \\
Thm.~\ref{thm:weight-neg1} (Weight $-1$ splitting) & \texttt{WeightNegOne} & \texttt{d1NegOne\_injective}, \texttt{gaugeShiftAlpha\_vanishes\_on\_edges}, \texttt{weightNegOne\_gauge\_shift\_eq}, \texttt{weightNegOne\_isLie2Cocycle\_iff}, \texttt{weightNegOne\_alpha\_in\_disjVicinalInc}, \texttt{weightNegOne\_pureBeta\_iff}, \texttt{liftNegOne\_isLie2Cocycle} \\
Cor.~\ref{cor:girth5-full} (Girth $\ge 5$, $\delta \ge 3$) & \texttt{Basic} & \texttt{girth\_ge\_five\_minDeg3\_disjVicinal\_iff} \\
\bottomrule
\end{tabular}
\end{table}

\paragraph{AI Assistance Disclosure.}
AI-assisted tools were used during the preparation of this manuscript for literature search, exploratory algebra, Lean~4 proof engineering, and \LaTeX{} typesetting. All mathematical statements, proofs, citations, Lean~4 kernel verifications, and computational checks were independently audited and verified by the author, who takes full responsibility for the content of this paper.


\end{document}